\documentclass[10pt]{article}
\usepackage[T1]{fontenc}
\usepackage{lmodern}
\usepackage{amsmath,amssymb,amsthm,mathtools}
\usepackage{mathrsfs}
\usepackage[a4paper,margin=27mm]{geometry}
\usepackage{microtype}
\usepackage{tikz}
\usepackage{float}
\usepackage{caption}
\usepackage[colorlinks=true,linkcolor=blue,citecolor=blue,urlcolor=blue]{hyperref}
\allowdisplaybreaks[2]
\numberwithin{equation}{section}
\newtheorem{theorem}{Theorem}[section]
\newtheorem{lemma}[theorem]{Lemma}
\newtheorem{proposition}[theorem]{Proposition}
\newtheorem{corollary}[theorem]{Corollary}
\newtheorem{conjecture}[theorem]{Conjecture}
\theoremstyle{definition}
\theoremstyle{remark}\newtheorem*{remark}{Remark}
\newcommand{\N}{\mathbb Z_{\ge0}}
\newcommand{\Rat}{\mathbb Q}

\newcommand{\diag}{\operatorname{diag}}
\newcommand{\bino}[2]{\genfrac{[}{]}{0pt}{}{#1}{#2}_{q}}
\hypersetup{
pdftitle={A unified proof of eight conjectures 
	of CMPP and KRTW on coloured partitions},
 pdfauthor={Olivia X. M. Yao},
 pdfsubject={Eight conjectures of Kanade, Russell, Tsuchioka and Warnaar},
 pdfkeywords={Coloured partitions, Hall-Littlewood functions, Rogers-Ramanujan identities, affine Lie algebra characters, determinantal identities, q-difference equations}}
\title{A unified proof of eight conjectures\\
of CMPP and KRTW on coloured partitions}
{\small
	\author{ \normalsize  Olivia X. M. Yao\\
		\small  School of Mathematical Sciences\\
		\small	Suzhou University of Science and Technology\\
		\small	Suzhou 215009, Jiangsu, P. R. China\\
		\small	\texttt{ yaoxiangmei@163.com } }
}
\date{}

\begin{document}
\maketitle

\noindent\textbf{Abstract.}
We give a unified proof of eight conjectures on coloured partitions given  by
Kanade, Russell, Tsuchioka and Warnaar (KRTW). These include two families
of product formulas conjectured by Capparelli, Meurman, A.~Primc and
M.~Primc (CMPP) and a third proposed by M.~Primc. We express a generating
function for multisets of intervals as a sum of Hall--Littlewood functions.
A finite dual Cauchy identity yields determinantal solutions of the associated
$q$-difference equations. By adjoining rows to the matrices and evaluating
the determinants, we obtain all three families of products for arbitrary
boundary multiplicities. We also deduce the corresponding character identities
in types A and D and prove the Hall--Littlewood and multiple-sum refinements
of KRTW.



\section{Introduction}\label{sec:intro}
The objective of 
  this paper is to  give a unified proof of eight conjectures on
coloured partitions stated by Kanade, Russell, Tsuchioka and Warnaar~\cite{KRTW2026}.
For arbitrary boundary multiplicities, we prove the three families of infinite
product identities conjectured by Capparelli, Meurman, A.~Primc and
M.~Primc~\cite{CMPP2022} and by M.~Primc~\cite{Primc2024}.
We deduce the corresponding specialized character identities in types A and D.
For $(k,0,\ldots,0)$ in each of the three families and
$(0,\ldots,0,k)$ in type A, we express the generating functions counting
admissible coloured partitions by size and number of parts as sums of
Hall--Littlewood functions. We then derive the four conjectured multiple-sum identities.

Let us begin with some background and definitions. The famous Rogers--Ramanujan identities \cite{Rogers1894} are
\begin{align}
 \sum_{r\ge0}\frac{q^{r^2}}{(q;q)_r}
 &=\frac{1}{(q,q^4;q^5)_\infty},\label{eq:intro-RR1}\\
 \sum_{r\ge0}\frac{q^{r(r+1)}}{(q;q)_r}
 &=\frac{1}{(q^2,q^3;q^5)_\infty}.\label{eq:intro-RR2}
\end{align}
Throughout this paper, $q$ is an indeterminate. We take an empty sum to be zero and an empty product or determinant to be one. For the $q$-shifted factorials we use the notation~\cite[Chapter~2]{Andrews1976}
\begin{align*}
 (a;q)_0\coloneqq 1,\qquad
 (a;q)_n&\coloneqq \prod_{j=0}^{n-1}(1-aq^j),\qquad
 (a;q)_\infty\coloneqq \prod_{j=0}^{\infty}(1-aq^j),\\
 (a_1,\ldots,a_m;q)_\infty  & \coloneqq  (a_1;q)_\infty (a_2;q)_\infty  \cdots (a_m;q)_\infty .
\end{align*}

Rogers~\cite{Rogers1894} first proved these two identities in 1894.
 Ramanujan \cite[Appendix~I]{RamanujanCollected} 
rediscovered them independently and sent them to Hardy without proof
in 1913. In 1917, Schur~\cite{Schur1917} independently proved both identities and
gave their partition interpretations.

A partition of a nonnegative integer $n$ is a finite sequence $\lambda=(\lambda_1,\ldots,\lambda_\ell)$ of positive integers satisfying $\lambda_1\ge\cdots\ge\lambda_\ell$ and $\lambda_1+\cdots+\lambda_\ell=n$. We denote this relation by $\lambda\vdash n$. The integers $\lambda_i$ are called the parts of $\lambda$ \cite[Chapter~1]{Andrews1976}. The size and length of $\lambda$ and the multiplicity of the part $j\ge1$ are given by
\[
 |\lambda|\coloneqq \sum_{i=1}^{\ell}\lambda_i,\qquad
 \ell(\lambda)\coloneqq \ell,\qquad
 f_j(\lambda)\coloneqq \#\{i:\lambda_i=j\}.
\]
We take $\lambda_i=0$ for $i>\ell(\lambda)$. The conjugate partition $\lambda'$ has parts
$\lambda'_j\coloneqq\#\{i:\lambda_i\ge j\}$ for $j\ge1$, and $2\lambda$ denotes
$(2\lambda_1,\ldots,2\lambda_\ell)$. In a partition or a boundary vector, $r^s$ denotes $s$ consecutive entries equal to $r$.

In the partition interpretation due to
MacMahon~\cite[pp.~33--36]{MacMahon1916}
and Schur~\cite{Schur1917}, \eqref{eq:intro-RR1} states that the number of partitions of $N$ in which successive parts differ by at least two equals the number of partitions of $N$ into parts congruent to $1$ or $4$ modulo $5$. In \eqref{eq:intro-RR2}, the smallest part must also be at least two, and the allowed residues are $2$ and $3$ modulo $5$. Lepowsky and Milne \cite{lepowsky-milne} showed that multiplying the product side of each Rogers--Ramanujan identity by $(q;q^2)_\infty^{-1}$ gives the principally specialized character of the corresponding level-three standard $A_1^{(1)}$-module. Lepowsky and Wilson \cite{lepowsky-wilson} subsequently proved these identities by means of vertex operators and $Z$-algebras.

Gordon \cite{Gordon1961} extended these partition theorems to odd moduli $2k+3$, where $k\ge1$. For $0\le a\le k$, his theorem equates the number of partitions of $N$ satisfying
\[
 \lambda_i-\lambda_{i+k}\ge2\quad(i+k\le\ell(\lambda)),
 \qquad f_1(\lambda)\le a,
\]
with the number of partitions of $N$ having no part congruent to $0$ or $\pm(a+1)$ modulo $2k+3$. The difference condition is equivalent to
\[
 f_j(\lambda)+f_{j+1}(\lambda)\le k\qquad(j\ge1).
\]
Equivalently, Gordon's theorem states that
\begin{equation}\label{eq:intro-gordon}
 \sum_{\substack{\lambda:\,f_j(\lambda)+f_{j+1}(\lambda)\le k\ (j\ge1)\\f_1(\lambda)\le a}}
 q^{|\lambda|}
 =\frac{(q^{a+1},q^{2k-a+2},q^{2k+3};q^{2k+3})_\infty}
 {(q;q)_\infty}.
\end{equation}

When $k=1$, the choices $a=1$ and $a=0$ give the partition interpretations of \eqref{eq:intro-RR1} and \eqref{eq:intro-RR2}, respectively. By taking the number of parts into account, Andrews~\cite{Andrews1974} obtained the refinement
\[
 \sum_{\substack{\lambda:\,f_j(\lambda)+f_{j+1}(\lambda)\le k\ (j\ge1)\\f_1(\lambda)\le a}}
 z^{\ell(\lambda)}q^{|\lambda|}
 =\sum_{r_1\ge\cdots\ge r_k\ge0}
 \frac{z^{r_1+\cdots+r_k}q^{r_1^2+\cdots+r_k^2+r_{a+1}+\cdots+r_k}}
 {(q;q)_{r_1-r_2}\cdots(q;q)_{r_{k-1}-r_k}(q;q)_{r_k}}.
\]

On setting $z=1$ and applying \eqref{eq:intro-gordon}, we obtain the Andrews--Gordon identities.
Bartlett and Warnaar \cite{BartlettWarnaar2015} expressed
the characters of certain highest-weight modules for the affine
Lie algebras $C_n^{(1)}$, $A_{2n}^{(2)}$ and $D_{n+1}^{(2)}$
in terms of modified Hall--Littlewood polynomials. Their character formulas relate Hall--Littlewood sums to identities of Rogers--Ramanujan type. Rains and Warnaar
\cite[Sections~5.2 and~5.3]{RainsWarnaar2021}
used bounded Littlewood identities to obtain character formulas and identities of Rogers--Ramanujan type for other affine Lie algebras.
More recently, Warnaar \cite{Warnaar2026AffineJT}
studied affine Jacobi--Trudi identities and related
$q,t$-Rogers--Ramanujan identities.

Capparelli, Meurman, A.~Primc and M.~Primc (CMPP)
\cite[Conjectures~3.3 and~4.1]{CMPP2022} conjectured two families of
infinite product identities for coloured partitions subject to restrictions
on the multiplicities of their parts. M.~Primc
\cite[Conjecture~2.1]{Primc2024} subsequently proposed a third family.
CMPP showed that the products in one of the two families are the principally
specialized characters of standard modules for the affine Lie algebra
$\mathrm{C}_{n}^{(1)}$.

The question remained whether the products in the other two families
also admit a character interpretation. Kanade, Russell, Tsuchioka and
Warnaar (KRTW) \cite[Propositions~A.1 and~A.2]{KRTW2026} answered this
question by applying the results of Griffin, Ono and Warnaar \cite{GOW2016}.
They identified these products with nonstandard specializations of the
characters of standard modules for $\mathrm{A}_{2n}^{(2)}$ and
$\mathrm{D}_{n+1}^{(2)}$. These results led KRTW
\cite[Conjectures~1.4 and~4.7]{KRTW2026} to conjecture expressions for the
bivariate generating functions of certain one-parameter families of CMPP
partitions in terms of Hall--Littlewood symmetric functions.

We now describe the three arrays, denoted by A, C and D, and state the
eight conjectures.

We denote a part of size $j\ge1$ and colour $c$ by $(j,c)$. A coloured partition $\pi$ is a finite multiset of such parts. Its multiplicities, size and length are given by
\begin{equation}\label{colouredfrequencies}
 f_j^{(c)}\coloneqq \#\{\text{occurrences of }(j,c)\text{ in }\pi\},\qquad
 |\pi|\coloneqq \sum_{c,j\ge1}j f_j^{(c)},\qquad
 \ell(\pi)\coloneqq \sum_{c,j\ge1}f_j^{(c)}.
\end{equation}
Thus we count parts of the same size but of different colours separately.

Throughout this paper, $\mathbf k=(k_0,\ldots,k_n)$ denotes a boundary vector of nonnegative integers. We write
\[
 k\coloneqq\sum_{i=0}^n k_i,\qquad
 \lambda_i\coloneqq\sum_{j=i}^n k_j\quad(1\le i\le n).
\]
In the product identities and their proofs, $\lambda$ denotes the partition so obtained, with zeros appended to length $n$.

In each of the following arrays, the entries at positive labels are the multiplicities of the allowed coloured parts. The entries at $-1$ and $0$ are fixed. We number the rows from bottom to top. A \emph{full path} consists of one entry from each row, with labels in adjacent rows differing by one. We say that a coloured partition is \emph{admissible} if the sum of the entries along each full path is at most $k$. The entries at $-1$ and $0$ are included in this sum. Only positive labels contribute to the size and length in \eqref{colouredfrequencies}. We use $\delta_{a,b}$ for the Kronecker delta. These conventions follow CMPP \cite{CMPP2022}, Primc \cite{Primc2024} and KRTW \cite[Sections~1 and~4]{KRTW2026}.
We denote the sets of admissible partitions of types A, C and D by
$\mathcal A_{\mathbf k}$, $\mathcal C_{\mathbf k}$ and $\mathcal D_{\mathbf k}$, respectively.

For type A there are $2n$ rows and $n$ colours, as in CMPP \cite[Section~4]{CMPP2022} and KRTW \cite[Section~1]{KRTW2026}. Row $2c-1$ consists of the even-labelled frequencies of colour $c$, and row $2c$ of its odd-labelled frequencies. The boundary entries are
\[
 f_0^{(c)}= k_0\delta_{c,1},\qquad f_{-1}^{(c)}= k_c\qquad(1\le c\le n).
\]

For $n=0$, $\mathcal A_{\mathbf k}$ consists of the empty partition. For $n=1$, the path inequalities reduce to Gordon's inequalities with at most $k_1$ ones.

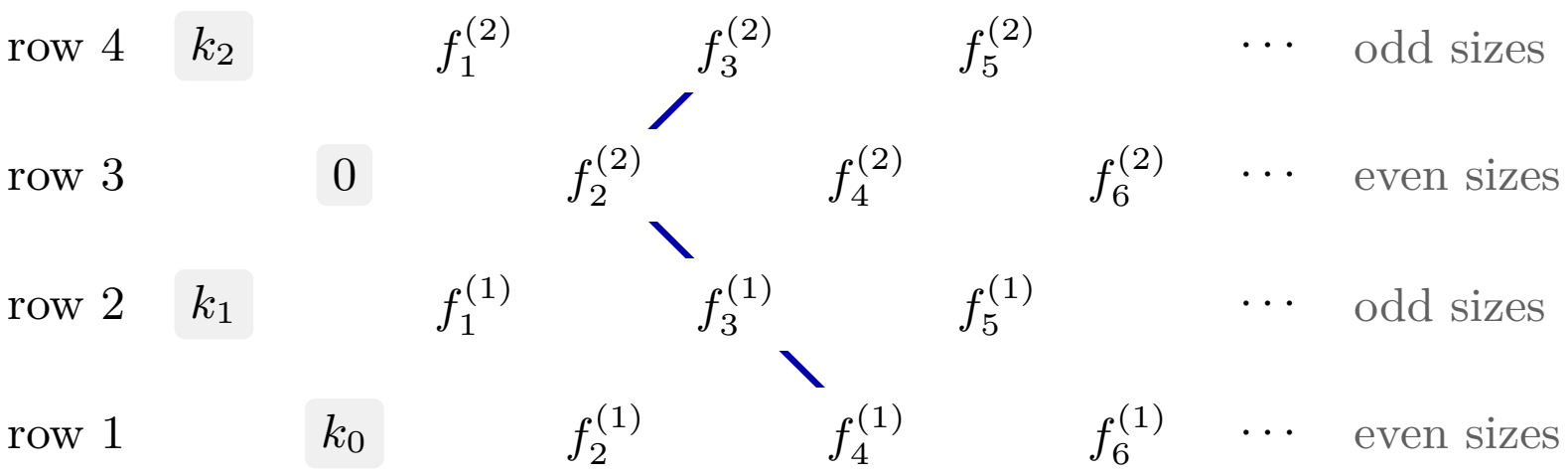
\begin{figure}[H]
\centering
\begin{tikzpicture}[x=0.87cm,y=0.86cm,
 every node/.style={font=\small,inner sep=3pt},
 freq/.style={fill=white},boundary/.style={fill=gray!12,rounded corners=2pt}]
 \draw[blue!65!black,very thick] (4,3)--(3,2)--(4,1)--(5,0);
 \node[anchor=east] at (-0.55,3) {row $4$};
 \node[anchor=east] at (-0.55,2) {row $3$};
 \node[anchor=east] at (-0.55,1) {row $2$};
 \node[anchor=east] at (-0.55,0) {row $1$};
 \node[boundary] at (0,3) {$k_2$};
 \node[boundary] at (1,2) {$0$};
 \node[boundary] at (0,1) {$k_1$};
 \node[boundary] at (1,0) {$k_0$};
 \foreach \j/\xx in {1/2,3/4,5/6}{
  \node[freq] at (\xx,3) {$f_{\j}^{(2)}$};
  \node[freq] at (\xx,1) {$f_{\j}^{(1)}$};
 }
 \foreach \j/\xx in {2/3,4/5,6/7}{
  \node[freq] at (\xx,2) {$f_{\j}^{(2)}$};
  \node[freq] at (\xx,0) {$f_{\j}^{(1)}$};
 }
 \foreach \yy in {0,1,2,3}{\node at (8.1,\yy) {$\cdots$};}
 \node[anchor=west,text=gray!75!black] at (8.6,3) {odd sizes};
 \node[anchor=west,text=gray!75!black] at (8.6,2) {even sizes};
 \node[anchor=west,text=gray!75!black] at (8.6,1) {odd sizes};
 \node[anchor=west,text=gray!75!black] at (8.6,0) {even sizes};
\end{tikzpicture}
\caption{The type A array for $n=2$. The shaded entries are fixed. The indicated path gives \mbox{$f_3^{(2)}+f_2^{(2)}+f_3^{(1)}+f_4^{(1)}\le k_0+k_1+k_2$}.}
\label{fig:intro-path}
\end{figure}

For example, take $\mathbf k=(1,0,1)$ in Figure~\ref{fig:intro-path}. The partition with parts $(4,1)$ and $(3,2)$ has size $7$ and length $2$, so its contribution is $z^2q^7$. Only the first and last rows contain nonzero entries, all equal to one. Hence the sum along each path is at most $2$. A second copy of $(4,1)$ would raise the sum along the indicated path to $3$.

As in CMPP \cite[Section~3]{CMPP2022} and KRTW \cite[Section~4.1]{KRTW2026}, the type C array has one row for each of its $2n+1$ colours. Row $c$ contains the labels $j\ge-1$ for which $j+c$ is even. Its positive labels give the allowed sizes for colour $c$. The boundary entries are
\[
 f_{-1}^{(2c+1)}=k_c\quad(0\le c\le n),\qquad
 f_0^{(2c)}= 0\quad(1\le c\le n).
\]
The first and last rows have odd positive labels.

\begin{figure}[H]
\centering
\begin{tikzpicture}[x=0.87cm,y=0.86cm,every node/.style={font=\small,inner sep=3pt},freq/.style={fill=white},boundary/.style={fill=gray!12,rounded corners=2pt}]
 \draw[blue!65!black,very thick] (4,2)--(3,1)--(4,0);
 \node[anchor=east] at (-0.55,2) {$c=3$};
 \node[anchor=east] at (-0.55,1) {$c=2$};
 \node[anchor=east] at (-0.55,0) {$c=1$};
 \node[boundary] at (0,2) {$k_1$};
 \node[boundary] at (1,1) {$0$};
 \node[boundary] at (0,0) {$k_0$};
 \foreach \j/\xx in {1/2,3/4,5/6}{
  \node[freq] at (\xx,2) {$f_{\j}^{(3)}$};
  \node[freq] at (\xx,0) {$f_{\j}^{(1)}$};
 }
 \foreach \j/\xx in {2/3,4/5,6/7}{\node[freq] at (\xx,1) {$f_{\j}^{(2)}$};}
 \foreach \yy in {0,1,2}{\node at (8.1,\yy) {$\cdots$};}
 \node[anchor=west,text=gray!75!black] at (8.6,2) {odd sizes};
 \node[anchor=west,text=gray!75!black] at (8.6,1) {even sizes};
 \node[anchor=west,text=gray!75!black] at (8.6,0) {odd sizes};
\end{tikzpicture}
\caption{The type C array for $n=1$. Each row represents one colour. The indicated path gives \mbox{$f_3^{(3)}+f_2^{(2)}+f_3^{(1)}\le k_0+k_1$}.}
\label{fig:Cmodel}
\end{figure}
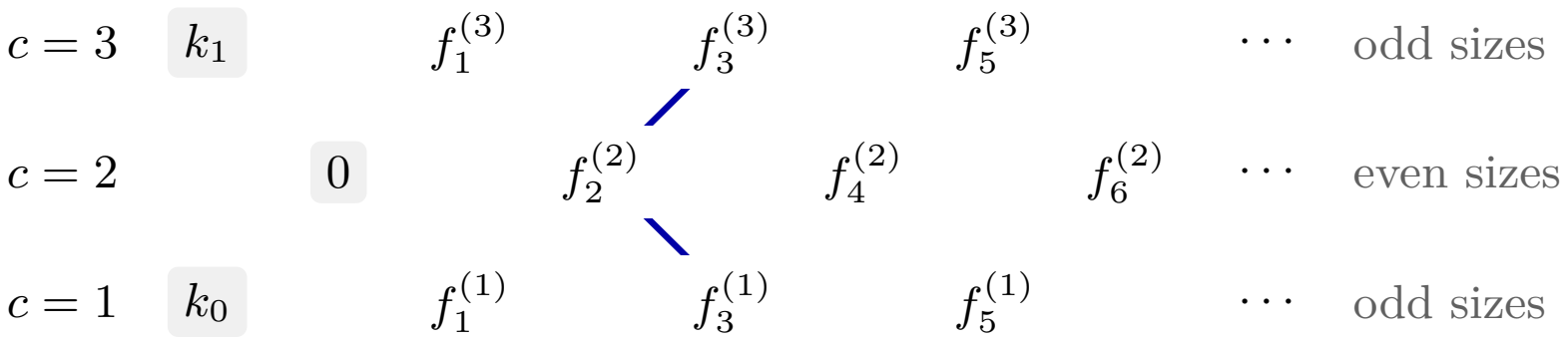

In Figure~\ref{fig:Cmodel}, take $\mathbf k=(1,1)$ and set $f_3^{(1)}=f_3^{(3)}=1$, with all other positive multiplicities zero. The two parts have the same size and different colours, so the partition has size $6$ and length $2$. The partition is admissible since the middle row consists of zeros and no entry exceeds one. Adding $(2,2)$ would raise the sum along the indicated path to $3$.

For $n\ge1$, the type D array has one row for each of its $2n-1$ colours, as in Primc \cite[Section~2]{Primc2024} and KRTW \cite[Section~4.1]{KRTW2026}. Row $c$ contains the labels $j\ge-1$ for which $j+c$ is odd. Its positive labels give the allowed sizes for colour $c$. The boundary entries are
\[
	\begin{split}
 f_{-1}^{(2c)}&=k_c\qquad(1\le c<n),\quad
 f_0^{(2c-1)}  = k_0\delta_{c,1}+k_n\delta_{c,n}\qquad(1\le c\le n).
 \end{split}
\]

The first and last rows have even labels. When $n=1$, the only boundary entry is $k_0+k_1$.

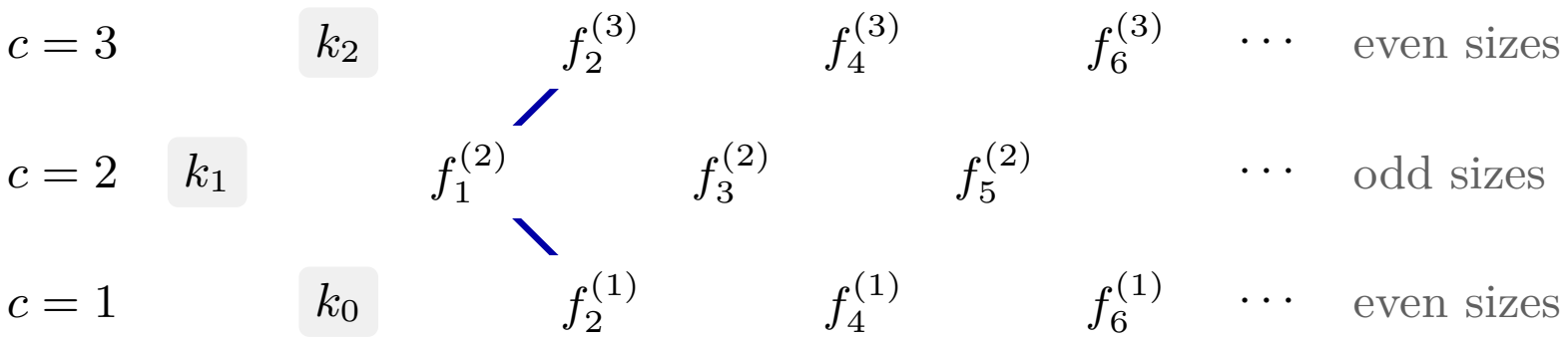
\begin{figure}[H]
\centering
\begin{tikzpicture}[x=0.87cm,y=0.86cm,every node/.style={font=\small,inner sep=3pt},freq/.style={fill=white},boundary/.style={fill=gray!12,rounded corners=2pt}]
 \draw[blue!65!black,very thick] (3,2)--(2,1)--(3,0);
 \node[anchor=east] at (-0.55,2) {$c=3$};
 \node[anchor=east] at (-0.55,1) {$c=2$};
 \node[anchor=east] at (-0.55,0) {$c=1$};
 \node[boundary] at (1,2) {$k_2$};
 \node[boundary] at (0,1) {$k_1$};
 \node[boundary] at (1,0) {$k_0$};
 \foreach \j/\xx in {2/3,4/5,6/7}{
  \node[freq] at (\xx,2) {$f_{\j}^{(3)}$};
  \node[freq] at (\xx,0) {$f_{\j}^{(1)}$};
 }
 \foreach \j/\xx in {1/2,3/4,5/6}{\node[freq] at (\xx,1) {$f_{\j}^{(2)}$};}
 \foreach \yy in {0,1,2}{\node at (8.1,\yy) {$\cdots$};}
 \node[anchor=west,text=gray!75!black] at (8.6,2) {even sizes};
 \node[anchor=west,text=gray!75!black] at (8.6,1) {odd sizes};
 \node[anchor=west,text=gray!75!black] at (8.6,0) {even sizes};
\end{tikzpicture}
\caption{The type D array for $n=2$. The indicated path gives \mbox{$f_2^{(3)}+f_1^{(2)}+f_2^{(1)}\le k_0+k_1+k_2$}. The three shaded entries are fixed.}
\label{fig:Dmodel}
\end{figure}

In Figure~\ref{fig:Dmodel}, take $\mathbf k=(1,0,1)$ and set $f_2^{(1)}=f_2^{(3)}=1$, with all other positive multiplicities zero. The partition has size $4$ and length $2$. It is admissible since only the first and last rows contain nonzero entries, all equal to one. Adding $(1,2)$ would give a path sum of $3>2$.

Following KRTW \cite[Section~5]{KRTW2026}, we define
\[
 G_{\mathbf k}(z,q)\coloneqq \sum_{\pi\in\mathcal G_{\mathbf k}}z^{\ell(\pi)}q^{|\pi|},
 \qquad (G,\mathcal G)\in\{(A,\mathcal A),(C,\mathcal C),(D,\mathcal D)\}.
\]

Thus $G_{\mathbf k}(1,q)$ counts admissible partitions by size. For the theta functions we use the notation of KRTW \cite[Section~1]{KRTW2026},
\[
 \theta(x;q)\coloneqq (x,q/x;q)_\infty,\quad
 \theta(x_1,\ldots,x_s;q)\coloneqq \prod_{a=1}^s\theta(x_a;q).
\]

\begin{conjecture}[{CMPP \cite[Conjecture 4.1]{CMPP2022}; KRTW \cite[Conjecture 1.2]{KRTW2026}}]\label{conj:intro-A}
For $n\ge0$ and every boundary vector $\mathbf k$,
\begin{align}
 A_{\mathbf k}(1,q)
 &=\frac{(q^{2k+2n+1};q^{2k+2n+1})_\infty^n}{(q;q)_\infty^n}
 \prod_{i=1}^n\theta(q^{\lambda_i+n-i+1};q^{2k+2n+1})\notag\\
 &\quad\times\prod_{1\le i<j\le n}
 \theta(q^{\lambda_i-\lambda_j-i+j},q^{\lambda_i+\lambda_j+2n-i-j+2};q^{2k+2n+1}).
 \label{eq:intro-A}
\end{align}
For $n=0$, both sides equal one.
\end{conjecture}

\begin{remark}
Tanay Wakhare~\cite{Wakhare} informed the author that he had obtained an independent proof of Conjecture~\ref{conj:intro-A}.
\end{remark}

For $n=1$ and $k\ge1$, Conjecture~\ref{conj:intro-A} reduces to Gordon's theorem \cite{Gordon1961}. For $k=1$, the product follows from the multicolour partition theorem of Jing, Misra and Savage \cite[Theorem~1.2]{JMS2001}. KRTW \cite[Section~3]{KRTW2026} described how the colours correspond to the boundary positions. Russell \cite{Russell2026} proved bivariate formulas for these cases by means of functional equations.
Kur\c{s}ung\"oz \cite{Kursungoz2026} gave a combinatorial construction of the related $k=1$ bivariate series using base partitions and moves.

Let $L(\Lambda)$ be an integrable highest-weight module of highest weight $\Lambda$. Write the fundamental weights and simple roots as $\Lambda_i$ and $\alpha_i$, respectively. Write $L(\Lambda)_\mu$ for its weight space of weight $\mu$. We define the character and the normalized character of $L(\Lambda)$ by
\[
 \operatorname{ch}L(\Lambda)\coloneqq \sum_\mu\dim L(\Lambda)_\mu e^\mu,
 \qquad \chi_\Lambda\coloneqq e^{-\Lambda}\operatorname{ch}L(\Lambda).
\]

These are the character conventions of KRTW \cite[Section~2.1]{KRTW2026}.
For $A_{2n}^{(2)}$, we use the nonstandard specialization
first considered by Griffin, Ono and Warnaar
\cite[Equation~(3.30)]{GOW2016}, namely,
\[
 \phi_A(e^{-\alpha_0})= -1,\qquad \phi_A(e^{-\alpha_i})= q\quad(1\le i\le n).
\]

\begin{conjecture}[{KRTW \cite[Conjecture 1.3]{KRTW2026}}]\label{conj:intro-A-char}
For $n\ge1$ and a boundary vector $\mathbf k$, let
$\Lambda=2k_0\Lambda_0+\sum_{i=1}^n k_i\Lambda_i$ be the highest weight of an $A_{2n}^{(2)}$ standard module. Then
\[
 A_{\mathbf k}(1,q)=\phi_A(\chi_\Lambda).
\]
\end{conjecture}

KRTW \cite[Equation~(1.5) and Proposition~A.1]{KRTW2026}, using the character formula of Griffin, Ono and Warnaar \cite[Equation~(3.31)]{GOW2016}, showed that $\phi_A(\chi_\Lambda)$ equals the product in \eqref{eq:intro-A}. As KRTW observed, Conjectures~\ref{conj:intro-A} and~\ref{conj:intro-A-char} are therefore equivalent for $n\ge1$. In particular, the partition theorems for $n=1$ and for $k=1$ give the corresponding character identities. The highest weight in Conjecture~\ref{conj:intro-A-char} has level $2k$.

The bivariate conjectures involve the symmetric functions of Hall and Littlewood, as described by Littlewood \cite{Littlewood1961}. We use Macdonald's definition of $P_\mu$ \cite[Chapter~III, Sections~1--2]{Macdonald1979}. For $L\ge\ell(\mu)$, it is
\begin{equation}\label{HLdefinition}
 P_\mu(x_1,\ldots,x_L;t)
 \coloneqq \frac{1}{v_\mu^{(L)}(t)}
 \sum_{\sigma\in\mathfrak S_L}\sigma\left(
 x_1^{\mu_1}\cdots x_L^{\mu_L}
 \prod_{i<j}\frac{x_i-tx_j}{x_i-x_j}\right),
\end{equation}
where
\[
 v_\mu^{(L)}(t)\coloneqq \prod_{a\ge0}\prod_{h=1}^{f_a(\mu)}\frac{1-t^h}{1-t}.
\]

Here $f_0(\mu)=L-\ell(\mu)$ counts the zero parts among the first $L$ parts. At $t=1$, we interpret $(1-t^h)/(1-t)$ as $1+t+\cdots+t^{h-1}$ evaluated at $t=1$. At coincident variables or zeros of the normalizing factor we evaluate the polynomial after cancellation. Adjoining a zero variable leaves $P_\mu$ unchanged, giving the corresponding symmetric function in infinitely many variables. Set $\mathbf x_q=(1,q,q^2,\ldots)$. We take the principal specialization $x_i=q^{i-1}$ coefficientwise.
\begin{conjecture}[{KRTW \cite[Conjecture 1.4]{KRTW2026}}]\label{conj:intro-A-HL}
For $k\ge0$ and $n\ge1$,
\begin{align*}
 A_{0^n,k}(z,q)
 &=\sum_{\lambda:\lambda_1\le k}(zq)^{|\lambda|}
 P_{2\lambda}(\mathbf x_q;q^{2n-1}),\\
 A_{k,0^n}(z,q)
 &=\sum_{\lambda:\lambda_1\le k}(zq^2)^{|\lambda|}
 P_{2\lambda}(\mathbf x_q;q^{2n-1}).
\end{align*}
\end{conjecture}

Taking $a=0$ in KRTW \cite[Proposition~3.2, Equation~(3.9a)]{KRTW2026} gives
\[
 A_{k,0^n}(z,q)=A_{0^n,k}(zq,q).
\]
Hence either of the two identities in Conjecture~\ref{conj:intro-A-HL} determines the other.

For $k=0$ both series equal one. For $n=1$ and $k\ge1$, these are the two refinements of Gordon's theorem obtained by Andrews \cite{Andrews1974} at $a=k$ and $a=0$, respectively. Their Hall--Littlewood forms follow from Macdonald's principal specialization formula \cite[Chapter~III, Section~2]{Macdonald1979}. Stembridge \cite{Stembridge1990} used such specializations to recover Rogers--Ramanujan identities. For every $n\ge1$, KRTW \cite[Proposition~3.1]{KRTW2026} proved both identities when $k=1$. For $k,n\ge1$, Griffin, Ono and Warnaar \cite[Theorem~1.1]{GOW2016} evaluated the two Hall--Littlewood sums at $z=1$ as the products for the corresponding boundary vectors.

Conjecture~\ref{conj:intro-A-HL} thus refines the product and character identities for the boundary vectors $(0^n,k)$ and $(k,0^n)$ by keeping track of the number of parts. For example, when $k=n=1$, the specialization of Griffin, Ono and Warnaar \cite[Equation~(2.7)]{GOW2016}, also proved by KRTW \cite[Proposition~2.1]{KRTW2026}, gives
\[
 P_{(2^r)}(\mathbf x_q;q)=\frac{q^{r(r-1)}}{(q;q)_r}
\]
for $r\ge0$. The first generating function is therefore $\sum_{r\ge0}z^rq^{r^2}/(q;q)_r$, which gives the first Rogers--Ramanujan identity at $z=1$.

\begin{conjecture}[{CMPP \cite[Conjecture 3.3]{CMPP2022}; KRTW \cite[Conjecture 4.1]{KRTW2026}}]\label{conj:intro-C}
For $n\ge0$ and every boundary vector $\mathbf k$,
\begin{align}
 C_{\mathbf k}(1,q)
 &=\frac{(q^{k+n+1};q^{2k+2n+2})_\infty(q^{2k+2n+2};q^{2k+2n+2})_\infty^n}
 {(q;q^2)_\infty(q;q)_\infty^n}\prod_{i=1}^n\theta(q^{\lambda_i+n-i+1};q^{k+n+1})\notag\\
 &\quad\times\prod_{1\le i<j\le n}
 \theta(q^{\lambda_i-\lambda_j-i+j},q^{\lambda_i+\lambda_j+2n-i-j+2};q^{2k+2n+2}).
 \label{eq:intro-C}
\end{align}
\end{conjecture}

Ding \cite[Theorem~3, Equation~(1.11)]{Ding2026} proved
Conjecture~\ref{conj:intro-C} for $n\ge1$ and an arbitrary boundary vector
$\mathbf k$. His product agrees with \eqref{eq:intro-C}. Section~\ref{sec:Cproduct}
gives a different proof by means of determinants. For $n=0$,
\eqref{eq:intro-C} follows since each odd part may occur at most $k$ times.

CMPP \cite[Conjecture 3.3]{CMPP2022} identified this product, for $n\ge2$, with the principally specialized $C_n^{(1)}$ character of affine level $k$ and highest weight $\sum_{i=0}^n k_i\Lambda_i$. Here principal specialization means $e^{-\alpha_i}\mapsto q$ for every $0\le i\le n$. Primc and \v{S}iki\'c \cite{PrimcSikic2016}
constructed combinatorial bases for level-one standard modules
of type $C_n^{(1)}$ and obtained a family of partition identities of
Rogers--Ramanujan type. For rank and level both at least two, the vector $(k,0^n)$ occurs in the basis conjecture of Primc and \v{S}iki\'c \cite{PrimcSikic2019}. Primc and Trup\v{c}evi\'c \cite[Theorem~2.1 and Remark~2.2]{PrimcTrupcevic2025} proved the basis conjecture and obtained the product for $(k,0^n)$ at every positive level $k$. For $k=1$, Jing, Misra and Savage \cite{JMS2001} obtained the products for all boundary positions. Dousse and Konan \cite{DousseKonan2022} proved level-one character formulas using perfect crystals, and Russell \cite{Russell2026} gave bivariate formulas and functional equations. For $n=1$, Meurman and Primc \cite{MeurmanPrimc1999} constructed the corresponding standard-module bases in type $A_1^{(1)}$. KRTW \cite[Section~4.1]{KRTW2026} described the correspondence with the array.

For the fixed vector $(k,0^n)$, the type C identity in Conjecture~\ref{conj:intro-CD-HL} also counts the number of parts. For $k,n\ge1$, Griffin, Ono and Warnaar \cite[Theorem~1.2]{GOW2016} evaluated its Hall--Littlewood sum at $z=1$ as the product in Conjecture~\ref{conj:intro-C}.

\begin{conjecture}[{Primc \cite[Conjecture 2.1]{Primc2024}; KRTW \cite[Conjecture 4.2]{KRTW2026}}]\label{conj:intro-D}
For $n\ge1$ and every boundary vector $\mathbf k$,
\begin{equation}\label{eq:intro-D}
 \begin{aligned}
 D_{\mathbf k}(1,q)
 &=\frac{(q^{2k+2n};q^{2k+2n})_\infty^n}{(q^2;q^2)_\infty(q;q)_\infty^{n-1}}\prod_{1\le i<j\le n}
 \theta(q^{\lambda_i-\lambda_j-i+j},q^{\lambda_i+\lambda_j+2n-i-j+1};q^{2k+2n}).
 \end{aligned}
\end{equation}
\end{conjecture}

Primc \cite[Conjecture 2.1]{Primc2024} proposed this family for rank at least two and positive chain bound, and KRTW \cite[Conjecture 4.2]{KRTW2026} expressed its product in the displayed form. For $n=1$, we use the known bounded-multiplicity product of KRTW \cite[Section~4.1]{KRTW2026},
\[
 D_{k_0,k_1}(1,q)=\frac{(q^{2k+2};q^{2k+2})_\infty}{(q^2;q^2)_\infty}.
\]

For $k=1$, the product follows from Jing, Misra and Savage \cite{JMS2001}, with the colour correspondence given by KRTW \cite[Section 4.1]{KRTW2026}.
Bartholdi \cite[Theorem~B]{Bartholdi2026} proved the case $n=k=2$ for all six boundary vectors by means of $q$-difference equations. Here $k=2$ is the upper bound for the sum along each path, and the corresponding highest weights below have level four.

For $n\ge2$, the product in Conjecture~\ref{conj:intro-D} has the character interpretation given below. For $k\ge1$ in this range, Griffin, Ono and Warnaar \cite[Theorem~1.3]{GOW2016} showed that the product for $(k,0^n)$ equals the type D Hall--Littlewood sum in Conjecture~\ref{conj:intro-CD-HL} at $z=1$.

For $D_{n+1}^{(2)}$, with $n\ge2$, we use the nonstandard
specialization first considered by Griffin, Ono and Warnaar
\cite[Section~3.5]{GOW2016}, following the conventions of
KRTW~\cite[Section~2.1, Equation~(2.2)]{KRTW2026}. We have
\[
 \phi_D(e^{-\alpha_0})= -1,\qquad \phi_D(e^{-\alpha_n})= -1,
 \qquad \phi_D(e^{-\alpha_i})= q\quad(1\le i<n).
\]

\begin{conjecture}[{KRTW \cite[Conjecture 4.3]{KRTW2026}}]\label{conj:intro-D-char}
For $n\ge2$ and a boundary vector $\mathbf k$, let $L(\Lambda)$ be the
$D_{n+1}^{(2)}$ standard module of highest weight
\[
 \Lambda=2k_0\Lambda_0+\sum_{i=1}^{n-1}k_i\Lambda_i+2k_n\Lambda_n.
\]
Then
\[
 D_{\mathbf k}(1,q)=\phi_D(\chi_\Lambda).
\]
\end{conjecture}

In the conventions of KRTW \cite[Section~2.1]{KRTW2026}, the fundamental weights $\Lambda_0$ and $\Lambda_n$ have level one, and the interior fundamental weights have level two. Thus the displayed highest weight has level $2k$. KRTW \cite[Proposition~A.2]{KRTW2026} evaluated $\phi_D(\chi_\Lambda)$ as the right-hand side of \eqref{eq:intro-D}. The $k=1$ partition theorem of Jing, Misra and Savage \cite{JMS2001} therefore gives the corresponding boundary cases of the character formulation.

Thus, Conjectures~\ref{conj:intro-D} and~\ref{conj:intro-D-char} are equivalent for $n\ge2$.

For type D and $n\ge2$, the vector $(k,0^n)$ corresponds to the highest weight $2k\Lambda_0$ in Conjecture~\ref{conj:intro-D-char}.

\begin{conjecture}[{KRTW \cite[Conjecture 4.7]{KRTW2026}}]\label{conj:intro-CD-HL}
For every $k\ge0$,
\begin{align}
 C_{k,0^n}(z,q)
 &=\sum_{\lambda:\lambda_1\le k}(zq)^{|\lambda|}
 P_{2\lambda}(\mathbf x_q;q^{2n}) &&(n\ge0),\label{eq:intro-C-HL}\\
 D_{k,0^n}(z,q)
 &=\sum_{\lambda:\lambda_1\le k}(zq^2)^{|\lambda|}
 P_{2\lambda}(\mathbf x_q;q^{2n-2}) &&(n\ge1).\label{eq:intro-D-HL}
\end{align}
\end{conjecture}

KRTW \cite[Proposition~4.8]{KRTW2026} proved the type C formula for $n=0$, the type D formula for $n=1$, both formulas for $k=1$, and the type C formula at $z=1$ for all $k,n$. For $k,n\ge1$, the type C identity at $z=1$ follows from the theorem of Primc and Trup\v{c}evi\'c \cite{PrimcTrupcevic2025} for $(k,0^n)$ and the Hall--Littlewood evaluation of Griffin, Ono and Warnaar \cite[Theorem~1.2]{GOW2016}.

At $z=1$, the two identities give the $(k,0^n)$ cases of Conjectures~\ref{conj:intro-C} and~\ref{conj:intro-D}, respectively. For type C with $n=0$ and type D with $n=1$, the Hall--Littlewood parameter is $t=1$. The products in \eqref{Czerocase} and \eqref{Donecase} count partitions into odd and even parts, respectively, each part occurring at most $k$ times. When $k=0$, only the empty partition contributes.

To state the last conjecture, we recall the multiple sum of KRTW \cite[Section~5]{KRTW2026}, based on Griffin, Ono and Warnaar \cite[Lemma~2.1]{GOW2016}. For integers $d\ge0$ and $i$, we use the finite $q$-binomial coefficients of Gasper and Rahman \cite{GasperRahman2004},
\[
\bino{d}{i}\coloneqq
\begin{cases}
 \dfrac{(q;q)_d}{(q;q)_i(q;q)_{d-i}}, & 0\le i\le d,\\[4pt]
 0, & \text{otherwise}.
\end{cases}
\]

The same formula with base $t$ gives $\begin{bmatrix}d\\i\end{bmatrix}_t$. For $m\ge1$, set $t=q^m$ and define
\[
 \begin{aligned}
 \mathrm{HL}_{k,m}(z,q)&\coloneqq
 \sum_{\substack{0=\mu^{(m)}\subseteq\cdots\subseteq\mu^{(1)}\subseteq\mu^{(0)}\\
 (\mu^{(0)})'\text{ even},\;\ell(\mu^{(0)})\le2k}}
 (zq)^{|\mu^{(0)}|/2}\\
 &\quad\times
 \prod_{i=1}^{2k}\left\{
 \frac{1}{(t;t)_{\mu_i^{(0)}-\mu_{i+1}^{(0)}}}
 \prod_{a=1}^{m}q^{\mu_i^{(a)}}
 t^{\binom{\mu_i^{(a-1)}-\mu_i^{(a)}}{2}}
 \begin{bmatrix}\mu_i^{(a-1)}-\mu_{i+1}^{(a)}\\
 \mu_i^{(a-1)}-\mu_i^{(a)}\end{bmatrix}_{t}
 \right\}.
 \end{aligned}
\]
Here $\mu\subseteq\nu$ means $\mu_i\le\nu_i$ for every $i$. The condition $(\mu^{(0)})'$ even means that each part of the conjugate partition is even. In particular, $|\mu^{(0)}|/2$ is an integer.

\begin{conjecture}[{KRTW \cite[Conjecture 5.1]{KRTW2026}}]\label{conj:intro-nested}
For $k\ge0$ and $n\ge1$,
\begin{align*}
 A_{0^n,k}(z,q)&=\mathrm{HL}_{k,2n-1}(z,q),\\
 A_{k,0^n}(z,q)&=\mathrm{HL}_{k,2n-1}(zq,q),\\
 C_{k,0^n}(z,q)&=\mathrm{HL}_{k,2n}(z,q),\\
 D_{k,0^n}(z,q)&=\mathrm{HL}_{k,2n-2}(zq,q),
\end{align*}
where the D identity requires $n\ge2$.
\end{conjecture}

In the notation of KRTW~\cite[Section~5]{KRTW2026}, the identity of Griffin, Ono and Warnaar~\cite[Lemma~2.1 and the preceding expansion]{GOW2016} reads
\begin{equation}\label{nestedknown}
 \mathrm{HL}_{k,m}(z,q)=\sum_{\lambda:\lambda_1\le k}(zq)^{|\lambda|}
 P_{2\lambda}(\mathbf x_q;q^m)\qquad(k\ge0,\ m\ge1).
\end{equation}

KRTW \cite[Section~5]{KRTW2026} used \eqref{nestedknown} to formulate these four identities. For the first and third identities, take $m=2n-1$ and $m=2n$, respectively. For the second and fourth identities, replace $z$ by $zq$ and take $m=2n-1$ and $m=2n-2$, respectively. Thus, whenever $m\ge1$, each identity in Conjecture~\ref{conj:intro-nested} is equivalent to its counterpart in Conjectures~\ref{conj:intro-A-HL} and~\ref{conj:intro-CD-HL}. In particular, the cases $k=1$ and the type A cases $n=1$ follow from the results cited above. The two cases in which the Hall--Littlewood parameter is $t=1$ are included in Conjecture~\ref{conj:intro-CD-HL}.

We now outline the proof of Conjectures~\ref{conj:intro-A}--\ref{conj:intro-nested}.
In Section~\ref{sec:prelim}, we relate multisets of intervals to Hall--Littlewood
functions. We solve the resulting $q$-difference equations by means of
a finite dual Cauchy identity. By adjoining rows to the matrices in these
determinantal solutions, we obtain the product formulas for arbitrary
boundary multiplicities. In Sections~\ref{sec:Aproduct} and~\ref{sec:Abivariate}, we prove the
product and character identities and the two bivariate identities for
type A. In Sections~\ref{sec:Cproduct} and~\ref{sec:Dproduct}, we derive
the product formulas for types C and D, respectively.
In Section~\ref{sec:CDbivariate}, we deduce the bivariate identities for
types C and D and the four multiple-sum identities. We conclude with
a few remarks in Section~\ref{sec:conclusion}.

\subsection*{Methodology}

The author developed and independently verified the mathematical arguments and takes full responsibility for the manuscript’s final content. The key step
is to express the generating functions for multisets of intervals as
determinants. Adjoining rows to the moment matrices allows us to treat
arbitrary boundary multiplicities.

The author used OpenAI's ChatGPT-5.6 Sol and Codex to explore possible approaches
to the proofs, check calculations   and revise the manuscript.

\section{An interval identity for Hall--Littlewood functions}\label{sec:prelim}

Let $k,d\ge0$. Consider a finite multiset of integer intervals $[a,b]$ with $0\le a\le b\le a+d$, and let $f_{a,b}$ denote the multiplicity of $[a,b]$. A \emph{chain} is a set of distinct intervals totally ordered by inclusion. Its \emph{weight} is the sum of their multiplicities. Let $\mathcal I_{k,d}$ denote the set of all such multisets in which every chain has weight at most $k$. We define
\[
	E_{k,d}(y)\coloneqq \sum_{I\in\mathcal I_{k,d}}
	y^{\sum_{a,b}f_{a,b}}q^{\sum_{a,b}(a+b)f_{a,b}}.
\]

For example, $[0,2]$ and $[1,1]$, each with multiplicity one, contribute $y^2q^4$ to $E_{2,2}(y)$. If we add a second copy of $[1,1]$, the chain has weight three. The intervals $[0,0]$ and $[1,1]$ are incomparable, so both may occur when $k=1$.

For a finite set of intervals ordered by inclusion, these multiplicity vectors are the lattice points in $k$ times Stanley's chain polytope \cite[Definition~2.1]{Stanley1986}.

For the Hall--Littlewood sum, we write
\[
	F_k^{(d)}(y)\coloneqq \sum_{\lambda:\lambda_1\le k}y^{|\lambda|}
	P_{2\lambda}(\mathbf x_q;q^d).
\]

We shall prove in Theorem~\ref{intervaltheorem} that $E_{k,d}(y)=F_k^{(d)}(y)$. The correspondences in Sections~\ref{sec:Abivariate} and~\ref{sec:CDbivariate} and the relation \eqref{CDknownboundary} then give the bivariate identities of KRTW \cite[Conjectures~1.4 and~4.7]{KRTW2026}. Equation~\eqref{nestedknown} then gives the multiple sums in Conjecture~\ref{conj:intro-nested}.

To prove Theorem~\ref{intervaltheorem}, we derive a system of
$q$-difference equations for the interval generating functions.
We then use Stembridge's identity~\cite[Theorem~1.2]{Stembridge1990} to construct a matrix of moments. Lemma~\ref{dualCauchy} and
Theorem~\ref{transfer} enable us to express each generating function as a determinant of order $d$.

In a formal Laurent series in $q$, $[q^r]$ denotes the coefficient of $q^r$. For polynomials this is zero if $r<0$. We use the same notation for other variables.

For $r$ variables, write
\[
 \Delta(t_0,\ldots,t_{r-1})\coloneqq \prod_{0\le a<b<r}(t_b-t_a).
\]

For an $N\times N$ matrix $M=(m_{ij})_{0\le i,j<N}$ and $0\le r\le N$, consider the index sets
\[
 I=\{i_1<\cdots<i_r\},\qquad J=\{j_1<\cdots<j_r\},
 \qquad I,J\subseteq\{0,\ldots,N-1\}.
\]
The corresponding submatrix is
\[
 M_{I,J}\coloneqq (m_{i_a,j_b})_{1\le a,b\le r}.
\]
In $\det[m_{ij}]_{i\in I,\,j\in J}$, both index sets are in increasing order.
An asterisk in the first or second position denotes all rows or all columns, respectively. This convention also applies to rectangular matrices.
We write $e_j$ for the unit column with a one in position $j$, and $I_m$ for the identity matrix of order $m$, omitting the subscript when clear.

Write $I^c=\{0,\ldots,N-1\}\setminus I$ and $\sum I=\sum_{i\in I}i$.
For $|I|=k$, the sign of the permutation listing the elements of $I$
and then those of $I^c$, each in increasing order, is
\begin{equation}\label{Hodgesign}
 \varepsilon_I\coloneqq (-1)^{\sum_{i\in I}i-\binom{k}{2}}.
\end{equation}

For distinct $u_0,\ldots,u_{L-1}$ we shall use Jacobi's
complementary-minor identity~\cite{Jacobi1841,Gantmacher1959} for a
Vandermonde matrix. Set
\[
 \omega_j\coloneqq \frac{1}{\prod_{h\ne j}(u_j-u_h)}.
\]

These are the standard barycentric weights \cite[Equation~(3.2)]{BerrutTrefethen2004}. If $J,J_0\subseteq\{0,\ldots,L-1\}$ are $d$-element subsets and $S,S_0$ are their respective complements, Jacobi's identity gives
\begin{equation}\label{complementV}
 \frac{(-1)^{\sum J}\Delta(u_S)}{(-1)^{\sum J_0}\Delta(u_{S_0})}
 =\frac{\Delta(u_J)\prod_{j\in J}\omega_j}
 {\Delta(u_{J_0})\prod_{j\in J_0}\omega_j}.
\end{equation}
Here $u_J$ denotes the tuple $(u_j)_{j\in J}$ with the indices in increasing order. We use the same convention for the other subsets.

For a finite list of variables $X=(x_1,\ldots,x_L)$, Stembridge's bounded Hall--Littlewood identity for even parts~\cite[Theorem~1.2]{Stembridge1990}, in the form of Jouhet and Zeng~\cite[Equation~(4)]{JouhetZeng2005}, reads
\begin{equation}\label{boundedLittlewood}
 \sum_{\lambda:\lambda_1\le k}P_{2\lambda}(X;t)
 =\sum_{\epsilon\in\{\pm1\}^L}
 \prod_{i=1}^L\frac{x_i^{k(1-\epsilon_i)}}{1-x_i^{2\epsilon_i}}
 \prod_{i<j}\frac{1-tx_i^{\epsilon_i}x_j^{\epsilon_j}}
 {1-x_i^{\epsilon_i}x_j^{\epsilon_j}},\qquad k\ge1.
\end{equation}
The sum on the left is over partitions with $\ell(\lambda)\le L$. We apply the identity for $k\ge1$ and treat $k=0$ separately below.

The standard symmetric group factor in the Hall--Littlewood symmetrizer \cite[Chapter III, Section 1]{Macdonald1979} is
\[
 \sum_{\sigma\in\mathfrak S_L}
 \prod_{i<j}\frac{t y_{\sigma(i)}-y_{\sigma(j)}}{y_{\sigma(i)}-y_{\sigma(j)}}
 =\prod_{j=1}^L(1+t+\cdots+t^{j-1}).
\]
Applying this to each block of equal parts, including zeros, gives $v_\mu^{(L)}(t)$ in \eqref{HLdefinition}.

For $d\ge1$, we group the intervals $[a,b]$ according to their left endpoint $a$. Set
\[
 \mathcal S_{k,d}\coloneqq \{h=(h_0,\ldots,h_{d-1})\in\mathbb Z^d:k\ge h_0\ge\cdots\ge h_{d-1}\ge0\}.
\]

For every $h\in\mathcal S_{k,d}$ we use the convention $h_d=0$.
Let $L(a,b)$ be the maximum weight of a chain of intervals $[u,v]$ with $u\le a$ and $v\ge b$. The empty chain has weight zero. In particular, $L(a,b)=0$ if $a<0$ or $b>a+d$.

In this notation, the recurrence of CMPP \cite[Section~5, Equation~(5.4)]{CMPP2022} takes the following form.

\begin{lemma}\label{lem:lastpassage}
For $0\le a\le b\le a+d$,
\begin{equation}\label{lastpassage}
 L(a,b)=f_{a,b}+\max\{L(a-1,b),L(a,b+1)\}.
\end{equation}
\end{lemma}
\begin{proof}
In a chain of intervals containing $[a,b]$, the smallest interval properly containing $[a,b]$, if present, contains $[a-1,b]$ or $[a,b+1]$. So do all larger intervals in the chain. Conversely, a chain of either kind extends by $f_{a,b}$ copies of $[a,b]$. Taking the maximum gives \eqref{lastpassage}.
\end{proof}
For fixed $a\ge0$, the two vectors $h,g\in\mathcal S_{k,d}$ are given by
\[
 h_r\coloneqq L(a-1,a+r),\qquad g_r\coloneqq L(a,a+1+r)
 \qquad(0\le r<d).
\]
Thus $h_r$ is the greatest weight of a chain of intervals with left endpoint less than $a$ that contain $[a,a+r]$. The corresponding maximum for $a+1$ is $g_r$. Applying \eqref{lastpassage} to the intervals $[a,a+r]$ gives
\begin{equation}\label{newmultiplicity}
 \begin{split}
 f_{a,a+r}&=g_{r-1}-\max(h_r,g_r)\quad(1\le r\le d),\quad
 0\le f_{a,a} \le k-\max(h_0,g_0).
 \end{split}
\end{equation}

For fixed $h,g\in\mathcal S_{k,d}$, equation \eqref{newmultiplicity} has a solution in nonnegative integers if and only if $g_{r-1}\ge h_r$ for $1\le r\le d$. For such $h,g$, set
\[
 m_r\coloneqq g_{r-1}-\max(h_r,g_r),\qquad
 a(h,g)\coloneqq \sum_{r=1}^d m_r,\qquad b(h,g)\coloneqq \sum_{r=1}^d r m_r.
\]

Then $m_r$ is the multiplicity of $[a,a+r]$. The quantities $a(h,g)$ and $b(h,g)$ give the number and total length of the positive-length intervals starting at $a$, counted with multiplicity. If the weight of one copy of $[a,a]$ is $y$, the weight of $[a,a+r]$ is $yq^r$. Summing over the possible multiplicities $s=f_{a,a}$ gives
\begin{equation}\label{eq:interval-matrix}
 T_{h,g}(y)\coloneqq
 \begin{cases}
 y^{a(h,g)}q^{b(h,g)}\displaystyle\sum_{s=0}^{k-\max(h_0,g_0)}y^s,
 &g_{r-1}\ge h_r\ (1\le r\le d),\\
 0,&\text{otherwise}.
 \end{cases}
\end{equation}

We call $T_k(y)\coloneqq(T_{h,g}(y))_{h,g\in\mathcal S_{k,d}}$ the transfer matrix and write $T(y)$ when $k$ is fixed. Formula \eqref{eq:interval-matrix} groups the recurrence of CMPP \cite[Section~5]{CMPP2022} by left endpoint. Increasing both endpoints by one replaces $y$ by $yq^2$.

For $h\in\mathcal S_{k,d}$, consider all finitely supported families $(f_{a,b})_{0\le a\le b\le a+d}$ of nonnegative integers for which there exist vectors $h^{(a)}\in\mathcal S_{k,d}$, $a\ge0$, with $h^{(0)}=h$, satisfying \eqref{newmultiplicity} with $h^{(a)},h^{(a+1)}$ in place of $h,g$ at each $a$. Given $h^{(a)}$ and the multiplicities, we find the next vector by proceeding from $r=d$ down to $r=1$. We define
\[
G_h(y)\coloneqq
\sum_f
y^{\sum_{a,b}f_{a,b}}
q^{\sum_{a,b}(a+b)f_{a,b}},
\]
where the outer sum is over these families and the inner sums are over $0\le a\le b\le a+d$. Write $G(y)\coloneqq(G_h(y))_{h\in\mathcal S_{k,d}}$ as a column vector. We denote the column of ones by $\mathbf1$ and the zero vector in $\mathcal S_{k,d}$ by $0$. If we require $a<L_0$, the contribution from $a\ge L_0$ is $1$ for every admissible $h^{(L_0)}$. As $L_0\to\infty$, the coefficient of each $q^m$ stabilizes, since an interval with $a\ge L_0$ has $a+b\ge2L_0$.

\begin{proposition}\label{prop:interval-recurrence}
The generating functions $G_h(y)$ satisfy
\begin{equation}\label{eq:interval-recurrence}
 G(y)=T(y)G(yq^2),\qquad G(0)=\mathbf1,\qquad G_0(y)=E_{k,d}(y).
\end{equation}
This system has a unique solution in $\Rat(q)[[y]]$ with constant vector $\mathbf1$.
\end{proposition}
\begin{proof}
For fixed $h$, group the intervals starting at zero by $g$. Summing over the choices in \eqref{newmultiplicity} gives the contribution $T_{h,g}(y)$. Subtracting one from both endpoints of each remaining interval gives $G_g(yq^2)$. Zero multiplicities give $G(0)=\mathbf1$, and the definition with $h=0$ gives $G_0(y)=E_{k,d}(y)$.

There are $\binom{k+d}{d}$ possible vectors $h$. By \eqref{eq:interval-matrix}, the only nonzero entry in row $h$ of $T(0)$ is $1$, in the column indexed by
\[
 g=(h_1,\ldots,h_{d-1},0).
\]

Thus $T(0)^d=\Pi$ and $T(0)^{d+1}=\Pi$, where $\Pi_{h,g}=1$ if $g=0$ and $\Pi_{h,g}=0$ otherwise. For $r\ne1$,
\begin{equation}\label{inverseconstant}
 (I-rT(0))^{-1}=\sum_{j=0}^{d-1}r^jT(0)^j+\frac{r^d}{1-r}\Pi.
\end{equation}

For $m>0$, comparison of the coefficients of $y^m$ in \eqref{eq:interval-recurrence} gives a linear equation for $[y^m]G(y)$ with coefficient matrix $I-q^{2m}T(0)$. Its inverse is given by \eqref{inverseconstant}. Induction on $m$ proves uniqueness and shows that each coefficient belongs to $\Rat(q)$.
\end{proof}

We next express the Hall--Littlewood series as a determinant. Write $C_j(w)\coloneqq w^j+w^{-j}$ for $j\in\tfrac12\mathbb Z$ and take $\tau^2=t$. For $y_i=x_i^{\epsilon_i}$ with $\epsilon_i\in\{\pm1\}$, the even-orthogonal Vandermonde evaluation \cite[Lemma~2, Equation~(2.5)]{Krattenthaler1999} gives
\begin{equation}\label{vandermondeRatio}
 \prod_{i<j}\frac{1-ty_i y_j}{1-y_i y_j}
 =\frac{\tau^{\binom L2}}{2\Delta(x_1+x_1^{-1},\ldots,x_L+x_L^{-1})}
 \det\bigl[C_{j-1}(\tau y_i)\bigr]_{1\le i,j\le L}, \qquad L\geq 1.
\end{equation}

Equivalently, the bounded identity \eqref{boundedLittlewood} of Stembridge \cite[Theorem~1.2]{Stembridge1990} can be written in the following determinantal form
\begin{equation}\label{finiteDet}
 \sum_{\lambda:\lambda_1\le k}P_{2\lambda}(X;t)
 =\frac{\tau^{\binom L2}
 \det\bigl[C_{j-1}(\tau x_i)-x_i^{2k+2}C_{j-1}(x_i/\tau)\bigr]_{1\le i,j\le L}}
 {2\prod_{i=1}^L(1-x_i^2)\Delta(x_1+x_1^{-1},\ldots,x_L+x_L^{-1})}, \qquad L\geq 1.
\end{equation}
Here $k\ge1$, and the factor $2$ corresponds to the convention $C_0=2$.

In the formulas for the moments and determinants, we write
\[
 N\coloneqq k+d,\qquad D\coloneqq\binom d2.
\]
For $k\ge0$ and $d\ge1$, set $A=vq^{-d}$ and $s=v^{1/2}q^{-d/2}$, so that $s^2=A$. We interpret fractional powers of $v$ formally. For $j\ge0$, define
\[
 u_j\coloneqq sq^j+s^{-1}q^{-j},\qquad X_j\coloneqq q^{-j}+Aq^j=su_j.
\]
We also set
\begin{align}
 \delta_j(A)&\coloneqq (-1)^jq^{\binom j2}\frac{1-Aq^{2j}}{1-A}
                  \frac{(A;q)_j}{(q;q)_j},\label{deltaj}\\
 w_j(v)&\coloneqq v^{(k+1)j/d}q^{(k+1)(j^2/d-j)},\notag\\
 \psi_j(v)&\coloneqq w_j(v)\delta_j(A),\notag\\
 \mathcal U_d(v)&\coloneqq \prod_{a=0}^d(vq^a;q^2)_\infty^{-1}.\label{Ud}
\end{align}

The next sum is related to the type~$C_d$ Rogers--Selberg sum of
Griffin, Ono and Warnaar \cite[Equation~(3.3)]{GOW2016}. In their notation,
take $m=k$, use the base $q^d$, and set $x_{a+1}=sq^a$ for $0\le a<d$.
Since $q^d s^2=v$, the Hall--Littlewood sum becomes $F_k^{(d)}(v)$.
We divide this sum by $\mathcal U_d(v)$ and derive the identity from \eqref{finiteDet}.

\begin{lemma}\label{bosonic}
Let $k,d\ge1$. For $j_a=a+d\ell_a$, where $\ell_a\in\N$ and $0\le a<d$,
\begin{equation}\label{bosonicformula}
 \frac{F_k^{(d)}(v)}{\mathcal U_d(v)}
 =\sum_{\ell_0,\ldots,\ell_{d-1}\ge0}
 \frac{\Delta(u_{j_0},\ldots,u_{j_{d-1}})}{\Delta(u_0,\ldots,u_{d-1})}
 \prod_{a=0}^{d-1}\frac{\psi_{j_a}(v)}{\psi_a(v)}.
\end{equation}
Only finitely many terms contribute to the coefficient of each power of $v$.
\end{lemma}
\begin{proof}
In \eqref{finiteDet}, set $t=q^d$, $\tau=q^{d/2}$ and $x_i=xq^{i-1}$, where $x=v^{1/2}$. By homogeneity, the left-hand side is the finite principal specialization of $F_k^{(d)}(v)$. The evaluation points become
\[
 u_j=xq^{j-d/2}+x^{-1}q^{d/2-j}\qquad(0\le j<L+d).
\]

The matrix on the right-hand side of \eqref{finiteDet} factors as $\mathscr A[C_r(xq^{j-d/2})]_{0\le j<L+d,\,0\le r<L}$. For $0\le i<L$, the only nonzero entries in row $i$ of the $L\times(L+d)$ matrix $\mathscr A$ are $1$ in column $i+d$ and $-x^{2k+2}q^{(2k+2)i}$ in column $i$. These two columns are consecutive in their residue class modulo $d$. Thus a maximal minor is nonzero precisely when one column from each residue class is omitted. Denote the omitted indices by $j_a$ as in the lemma.

The minor obtained by omitting columns $0,\ldots,d-1$ is equal to one. For each residue $a$, choose the vector in $\ker\mathscr A$ supported on that residue class and having coordinate $1$ at $a$. Its coordinate at $a+d\ell$ is
\begin{equation}\label{kernelweight}
 v^{(k+1)\ell}q^{(k+1)(d\ell^2+(2a-d)\ell)}
 =\frac{w_{a+d\ell}(v)}{w_a(v)}
\end{equation}
as we see by multiplying the successive relations $f(i+d)=x^{2k+2}q^{(2k+2)i}f(i)$. Let $K$ be the $(L+d)\times d$ matrix whose columns are these vectors, ordered by $a$, and set $J_0=\{0,\ldots,d-1\}$. The rectangular form of Jacobi's complementary-minor identity \cite[Chapter~I, Section~4]{Gantmacher1959} gives
\[
 \frac{\det\mathscr A_{*,J^c}}{\det\mathscr A_{*,J_0^c}}
 =(-1)^{\sum J-\sum J_0}
 \frac{\det K_{J,*}}{\det K_{J_0,*}},
 \qquad |J|=d.
\]
Here the complements are taken in $\{0,\ldots,L+d-1\}$. Write $\omega_j^{(L)}$ for the weight in \eqref{complementV} associated with $u_j$ among $u_0,\ldots,u_{L+d-1}$. On applying \eqref{complementV} to the Vandermonde determinant, the two signs $(-1)^{\sum J-\sum J_0}$ cancel. When we arrange the omitted columns by residue class, we apply the same permutation to the rows of the minor of $K$ and to the arguments of the Vandermonde determinant. Hence the ratio of the summand indexed by $J$ to the one indexed by $J_0$ is
\begin{equation}\label{finiteOmission}
 \frac{\Delta(u_{j_0},\ldots,u_{j_{d-1}})}{\Delta(u_0,\ldots,u_{d-1})}
 \prod_{a=0}^{d-1}
 \frac{w_{j_a}(v)}{w_a(v)}\frac{\omega_{j_a}^{(L)}}{\omega_a^{(L)}}.
\end{equation}
The factor $2$ in the evaluation minors cancels in the ratio.

Multiplying the differences $u_j-u_h$ gives
\begin{equation}\label{finiteWeights}
 \frac{\omega_j^{(L)}}{\omega_0^{(L)}}
 =(-1)^jq^{\binom j2}\frac{1-Aq^{2j}}{1-A}
 \frac{(q;q)_{L+d-1}}{(q;q)_j(q;q)_{L+d-1-j}}
 \frac{(A;q)_{L+d}}{(Aq^j;q)_{L+d}}.
\end{equation}
Here we have used the identity
\[
 u_b-u_a=s^{-1}q^{-b}(1-q^{b-a})(1-Aq^{a+b})\quad(a<b).
\]

For fixed $j$, expand \eqref{finiteWeights} in powers of $v$. In the coefficient of each $v^m$, the exponents in the omitted $q$-factors tend to infinity with $L$. Thus, for fixed $m$ and $r$, the coefficient of $v^mq^r$ eventually equals that in $\delta_j(A)$.

By \eqref{vandermondeRatio}, the summand indexed by $J_0$ is
\[
 \prod_{i=0}^{L-1}\frac1{1-vq^{2i}}
 \prod_{0\le i<j<L}\frac{1-vq^{i+j+d}}{1-vq^{i+j}}.
\]
This summand tends to $\mathcal U_d(v)$. To see this, we factor the quotient with exponents $i+j+d$ and $i+j$ into $d$ successive quotients. For each $0\le a<d$, cancellation over $j$ gives
\[
 \prod_{0\le i<j}\frac{1-vq^{i+j+a+1}}{1-vq^{i+j+a}}
 =\prod_{i\ge0}(1-vq^{2i+a+1})^{-1}.
\]
Multiplying these identities for $a=0,\ldots,d-1$, and including the diagonal factor, we obtain \eqref{Ud}.

The powers of $s^{-1}$ in the numerator and denominator of the Vandermonde ratio in \eqref{finiteOmission} cancel. The remaining factors in this ratio and the ratios of the $\omega_j^{(L)}$ are regular at $v=0$. By \eqref{kernelweight}, the coefficient of $v^m$ receives contributions only from tuples with $(k+1)\sum_a\ell_a\le m$. Since there are only finitely many such tuples, we may take the $q$-adic limit in each summand, which proves \eqref{bosonicformula}.
\end{proof}

For $k\ge0$, we define the moments in each residue class modulo $d$ by
\[
 H_{a,r}(v)\coloneqq \sum_{\substack{j\ge0\\j\equiv a\pmod d}}\psi_j(v)u_j^r,
 \qquad 0\le a<d,\quad r\ge0.
\]
These series belong to $\Rat(q^{1/(2d)})((v^{1/(2d)}))$. Indeed, the least exponent of $v$ in the $j$th summand is at least $(k+1)j/d-r/2$, which tends to infinity with $j$. In this field the substitution $v\mapsto vq^2$ sends $v^{1/(2d)}$ to $q^{1/d}v^{1/(2d)}$.

For $k\ge1$, multilinearity and Lemma~\ref{bosonic} give
\begin{equation}\label{leadingraw}
 F_k^{(d)}(v)
 =\frac{\mathcal U_d(v)\det\bigl[H_{a,r}(v)\bigr]_{0\le a,r<d}}
 {\Delta(u_0,\ldots,u_{d-1})\prod_{a=0}^{d-1}\psi_a(v)}.
\end{equation}

\begin{lemma}\label{shiftlemma}
With the indices of the residue classes taken modulo $d$,
\begin{equation}\label{rawshift}
 H_{a,r}(vq^2)=C(v)\bigl(H_{a+1,r+1}(v)-u_0H_{a+1,r}(v)\bigr),
\end{equation}
where
\[
	C(v)\coloneqq -\frac{qs}{v^{(k+1)/d}q^{(k+1)(1/d-1)}(1-Aq)(1-Aq^2)}.
\]
\end{lemma}

\begin{proof}
The definitions give
\[
 \frac{w_{j+1}(v)}{w_j(vq^2)}
 =v^{(k+1)/d}q^{(k+1)(1/d-1)},\qquad
 \frac{\delta_{j+1}(A)}{\delta_j(Aq^2)}
 =-\frac{q^j(1-Aq)(1-Aq^2)}{(1-q^{j+1})(1-Aq^{j+1})}.
\]

Also $u_j(vq^2)=u_{j+1}(v)$ and
\[
 q^{-j}(1-q^{j+1})(1-Aq^{j+1})=qs(u_{j+1}-u_0).
\]
These identities give \eqref{rawshift} term by term. For $a=d-1$, the new index runs through the positive multiples of $d$. The term with $j=0$ vanishes on account of the factor $u_j-u_0$.
\end{proof}

We next derive a relation among the moments in each residue class. Set
\begin{equation}\label{closureLaurent}
 P(t)\coloneqq \prod_{i=0}^{d-1}(1-sq^it),\qquad
 \mathcal L(t)\coloneqq \frac{t^{k+2}P(t)-t^{-k}P(t^{-1})}{1-t^2}.
\end{equation}
The numerator vanishes at $t=1$ and $t=-1$, so $\mathcal L$ is a Laurent polynomial. It is invariant under $t\mapsto t^{-1}$, and hence is a polynomial $\ell(u)$ in $u=t+t^{-1}$. Its degree is $N$, with
\[
 \ell(u)=\sum_{r=0}^N\ell_r u^r,\qquad
 \ell_N=(-1)^{d+1}A^{d/2}q^{D}.
\]

\begin{lemma}\label{closurelemma}
For each $0\le a<d$,
\begin{equation}\label{closure}
 \sum_{r=0}^N\ell_r H_{a,r}(v)=0.
\end{equation}
\end{lemma}
\begin{proof}
Set
\[
 B(t)\coloneqq \frac{t^{-N}(q^{1-d}t/s;q)_d}{1-t^2},\qquad
 b\coloneqq (-1)^dA^{-d/2}q^{-D}.
\]
For every $d$,
\[
 B(t)=\frac{b\,t^{-k}P(t^{-1})}{1-t^2}.
\]

The finite Pochhammer ratios in \eqref{deltaj} give, at $t=sq^j$,
\begin{equation}\label{telescopeidentity}
 \psi_{j+d}(v)B(tq^d)
 =\frac{b\,\psi_j(v)t^{k+2}P(t)}{1-t^2}.
\end{equation}
Indeed, we have
\[
 \frac{\psi_{j+d}}{\psi_j}
 =(-1)^dv^{k+1}q^{j(2k+2+d)+D}
 \frac{1-Aq^{2j+2d}}{1-Aq^{2j}}
 \frac{(Aq^j;q)_d}{(q^{j+1};q)_d}.
\]

On substituting the expression for $B(tq^d)$, we simplify the scalar factor by means of
\[
 (-1)^dq^{D-dN}v^{k+1}A^{-(k+1+d/2)}
 =(-1)^dA^{-d/2}q^{-D}=b,
\]
where we have used $v=Aq^d$. Subtracting $\psi_jB(t)$ from \eqref{telescopeidentity} yields
\[
 b\psi_j\ell(u_j)=\psi_{j+d}B(sq^{j+d})-\psi_jB(sq^j).
\]

Sum over $j=a,a+d,\ldots,a+dL$. The term at $j=a$ vanishes because $(q^{a+1-d};q)_d$ contains the factor $1-q^0$. In the term at $j=a+d(L+1)$, the least exponent of $v$ in $\psi_j$ tends to infinity, while that in $B(sq^j)$ is bounded below independently of $j$. Letting $L\to\infty$ proves \eqref{closure}.
\end{proof}

Since $\ell_N\ne0$, equation \eqref{closure} expresses $H_{a,N}$ as a linear combination of $H_{a,0},\ldots,H_{a,N-1}$.

Define the monic polynomials $U_r^A(X)$ by
\begin{equation}\label{Cheby}
 U_0^A(X)\coloneqq 1,\quad U_1^A(X)\coloneqq X,\quad
 U_r^A(X)\coloneqq XU_{r-1}^A(X)-AU_{r-2}^A(X)\quad(r\ge2).
\end{equation}
We use the finite $q$-binomial theorem of Gasper and Rahman \cite[p.~25, Exercise~1.2(vi)]{GasperRahman2004}, valid for every integer $d\ge0$,
\begin{equation}\label{finiteqbinomial}
	(x;q)_d=\sum_{i=0}^d(-1)^iq^{\binom i2}\bino di x^i.
\end{equation}

Set
\[
 p_N(X)\coloneqq \frac{s^N\ell(X/s)}{\ell_N}.
\]
Expanding $P(t)$ in \eqref{closureLaurent} by \eqref{finiteqbinomial} and using $U_m^{s^2}(X)=s^mU_m^1(X/s)$ gives
\begin{equation}\label{pN}
 p_N(X)=(-1)^dq^{-D}\sum_{i=0}^d
 (-1)^iq^{\binom i2}\bino di U_{k+i}^A(X).
\end{equation}

Indeed,
\[
 \frac{t^{m+2}-t^{-m}}{1-t^2}=-U_m^1(t+t^{-1}).
\]
In particular, $p_N$ is monic of degree $N$ and belongs to $\Rat(q)[A][X]$.

Define the $d\times N$ matrix $H^c(v)$ by
\begin{equation}\label{Chebymoments}
 H^c_{a,r}(v)\coloneqq \sum_{\substack{j\ge0\\j\equiv a\pmod d}}\psi_j(v)U_r^A(X_j),
 \qquad 0\le a<d,\quad0\le r<N.
\end{equation}
With respect to the ordered basis $U_0^A(X),\ldots,U_{N-1}^A(X)$, denote by $J_A$ the matrix of multiplication by $X$ modulo $p_N(X)$. Then
\begin{equation}\label{JA}
 J_Ae_r=e_{r+1}+Ae_{r-1},\qquad e_{-1}=0,\qquad
 \sum_{i=0}^d(-1)^iq^{\binom i2}\bino di e_{k+i}=0.
\end{equation}

The last of these relations follows from \eqref{pN} and determines $e_N$ in terms of $e_0,\ldots,e_{N-1}$. Define
\begin{equation}\label{KA}
 K_A\coloneqq (J_A-(1+A)I)\diag(1,q,\ldots,q^{N-1}),\qquad \kappa(v)\coloneqq C(v)/s.
\end{equation}

The recurrence \eqref{Cheby} implies
$U_r^{Aq^2}(qX)=q^rU_r^A(X)$, while $X_j(vq^2)=qX_{j+1}(v)$.
Lemmas~\ref{shiftlemma} and \ref{closurelemma} therefore give
\begin{equation}\label{matrixshift}
 H^c(vq^2)=\kappa(v)R H^c(v)K_A,
\end{equation}
where the permutation matrix $R$ is determined by $(RH^c)_a=H^c_{a+1\bmod d}$. Only in the last column does multiplication by $X$ give a polynomial of degree $N$. Equation \eqref{closure} gives the relation for this column.

For the rest of this section, write $E=\binom d3$ and $c_k=(-1)^kq^{-\binom k2}$. We shall use the factor
\begin{equation}\label{normalizedminor}
 Z(v)\coloneqq
 \frac{\mathcal U_d(v)}{\Delta(X_0,\ldots,X_{d-1})\prod_{a=0}^{d-1}\psi_a(v)}.
\end{equation}
Since $U_r^A(X)$ is monic of degree $r$, the change from the monomials to
$U_0^A(X),\ldots,U_{d-1}^A(X)$ leaves the determinant unchanged.
Replacing $u$ by $X=su$ multiplies the moment determinant and the Vandermonde product in \eqref{leadingraw} by the same factor $s^D$.
Consequently, for $k\ge1$, \eqref{leadingraw} gives
\begin{equation}\label{leadingminor}
 F_k^{(d)}(v)=Z(v)\det H^c_{*,\{0,\ldots,d-1\}}(v).
\end{equation}

\begin{lemma}\label{scalareval}
For $k\ge0$ and $d\ge1$, we have
\begin{align}
 \det K_A&=(-1)^{k+1}A^{k+1}q^{\binom N2-D}(Aq;q)_{d-1},\label{detK}\\
 Z(v)&=c_k\kappa(v)^d\det(R)\det(K_A)Z(vq^2).\label{Zshift}
\end{align}
\end{lemma}
\begin{proof}
Since $P(s^{-1})=0$, evaluating \eqref{closureLaurent} at $u_0=s+s^{-1}$ gives
\[
 \ell(u_0)=A^{(k+2)/2}(Aq;q)_{d-1},\qquad
 p_N(1+A)=(-1)^{d+1}A^{k+1}q^{-D}(Aq;q)_{d-1}.
\]
The characteristic polynomial of multiplication by $X$ modulo $p_N$ is $p_N$. Thus
\[
 \det K_A=(-1)^Np_N(1+A)q^{\binom N2},
\]
which gives \eqref{detK}. By the calculation in the proof of
Lemma~\ref{shiftlemma}, we have
\[
 \prod_{a=0}^{d-1}\frac{\psi_a(vq^2)}{\psi_a(v)}
 =\kappa(v)^d\psi_d(v)\prod_{a=1}^d(X_a-X_0),
\]
since $\psi_0=1$. The shifted Vandermonde is
\[
 \Delta(X_0(vq^2),\ldots,X_{d-1}(vq^2))
 =q^{D}\Delta(X_1,\ldots,X_d).
\]

Also $\mathcal U_d(v)/\mathcal U_d(vq^2)=\prod_{i=0}^d(1-vq^i)^{-1}$. Hence
\[
 \begin{split}
 \frac{Z(v)}{\kappa(v)^d Z(vq^2)}
 &=\frac{q^{D}\psi_d(v)\prod_{a=0}^{d-1}(X_d-X_a)}
 {\prod_{i=0}^d(1-vq^i)}\\
 &=(-1)^dv^{k+1}q^{-d}(Aq;q)_{d-1}.
 \end{split}
\]
To obtain the last equality, we substitute \eqref{deltaj} and
\[
 X_d-X_a=q^{-d}(1-q^{d-a})(1-Aq^{d+a}),
\]
and cancel the common factors. Since $\det R=(-1)^{d-1}$ and $v=Aq^d$,
\eqref{detK} gives \eqref{Zshift}.
\end{proof}

We now use partitions to index the rows and columns of $T_k(y)$.
For $h\in\mathcal S_{k,d}$, define the partition $\mu$ by
\begin{equation}\label{eq:partition-indices}
 \mu_i\coloneqq \#\{r\in\{0,\ldots,d-1\}:h_r\ge i\},\qquad 1\le i\le k.
\end{equation}
Conjugation gives a bijection between $\mathcal S_{k,d}$ and the partitions $\mu\subseteq(d^k)$, that is, the partitions with at most $k$ parts, each at most $d$. If $g$ corresponds to $\lambda$, the inequalities $g_{r-1}\ge h_r$ for $1\le r\le d$ are equivalent to
\[
 \mu_i\le\lambda_i+1\quad(1\le i\le k).
\]

In that case,
\[
 m_r=\#\{i:\lambda_i=r,\ \mu_i\le r\},\qquad
 k-\max(h_0,g_0)=\#\{1\le i\le k:\lambda_i=\mu_i=0\}.
\]
In terms of these partitions, \eqref{eq:interval-matrix} gives
\begin{equation}\label{partitionkernel}
 T_{\mu,\lambda}(y)=
 \mathbf1_{\{\mu_i\le\lambda_i+1\ (1\le i\le k)\}}
 \prod_{\substack{i:\lambda_i>0\\\mu_i\le\lambda_i}}(yq^{\lambda_i})
 \sum_{r=0}^{k-\max\{\ell(\lambda),\ell(\mu)\}}y^r.
\end{equation}
Here $\mathbf1_{\mathcal C}$ equals one if $\mathcal C$ holds and zero otherwise. With this indexing we write $G_\mu$ for $G_h$ and retain the
zero parts of $\mu$. When $k=0$ there is just one partition, and we set
$T_0(y)=[1]$ and $G_{\varnothing}(y)=1$.

Define the polynomials
\[
 P_a(x)\coloneqq (x;q)_a,\quad f_0(x)\coloneqq 1,\quad
 f_a(x)\coloneqq P_a(x)-P_{a-1}(x)=-q^{a-1}xP_{a-1}(x)\quad(a\ge1).
\]

We identify a polynomial of degree less than $N$ with its column of
coefficients in increasing powers of $x$. With $A=y$, the matrix $K_y$ in
\eqref{KA} acts on such a polynomial $p$ by
\begin{equation}\label{canonicaloperator}
 K_y p(x)\equiv (x+y/x-1-y)p(qx)-yp(0)/x\pmod{x^kP_d(x)},
 \qquad \deg(K_y p)<N.
\end{equation}
Indeed, the negative powers of $x$ cancel. For $p=x^r$ the resulting column is
$q^r(e_{r+1}+ye_{r-1}-(1+y)e_r)$. The relation for
$e_N$ in \eqref{JA} follows from the expansion of $x^kP_d(x)$ by
\eqref{finiteqbinomial}.

For $\lambda\subseteq(d^k)$, write $h_j=\lambda'_{j+1}$ for $0\le j<d$ as in \eqref{eq:partition-indices}.
Define the $N\times k$ matrix $A_\lambda$ and the $N\times d$ matrix
$Q_\lambda$ by their respective columns
\begin{equation}\label{paircolumns}
 A_\lambda\coloneqq\bigl(x^{i-1}f_{\lambda_{k+1-i}}(x)\bigr)_{1\le i\le k},
 \qquad Q_\lambda\coloneqq\bigl((q^jx)^{k-h_j}P_j(x)\bigr)_{0\le j<d}.
\end{equation}
In both matrices the column polynomials occur in order of increasing degree.

\begin{lemma}\label{dualCauchy}
Let $F$ and $M$ be matrices of sizes $k\times N$ and $d\times N$,
respectively. Then
\begin{equation}\label{pairing}
 \sum_{\lambda\subseteq(d^k)}
 \det(FA_\lambda)\det(MQ_\lambda)
 =(-1)^Dq^{E+kD}\det\begin{pmatrix} F\\ M\end{pmatrix}.
\end{equation}
\end{lemma}
\begin{proof}
For the matrices in \eqref{paircolumns}, we first show that
\begin{equation}\label{dualorth}
 \det[\,A_\mu\mid Q_\lambda\,]=(-1)^Dq^{E+kD}\delta_{\mu,\lambda}.
\end{equation}
If $\mu\not\subseteq\lambda$, take the largest $j$ for which
$\mu'_{j+1}>h_j$. Then $\mu_{h_j+1}=j+1$, and the column
$x^{k-h_j-1}f_{j+1}(x)$ of $A_\mu$ is proportional to
$(q^jx)^{k-h_j}P_j(x)$. If $\mu\subsetneq\lambda$, the sum of the
column degrees is $\binom N2+|\mu|-|\lambda|<\binom N2$.
In either case the determinant is zero.

For $\mu=\lambda$, exactly $h_j$ columns of $A_\lambda$ have degree
greater than $k-h_j+j$, and the remaining $k-h_j$ columns have smaller
degrees. Thus each of the degrees $0,1,\ldots,N-1$ occurs exactly once.
Arranging the columns in order of increasing degree gives the sign
$(-1)^{\sum_jh_j}=(-1)^{|\lambda|}$. The products of the leading
coefficients in $A_\lambda$ and $Q_\lambda$ are, respectively,
\[
 (-1)^{|\lambda|}q^{\sum_i\binom{\lambda_i}2}
 \quad\hbox{and}\quad
 (-1)^Dq^{E+kD-\sum_j jh_j}.
\]
Since $\sum_j jh_j=\sum_i\binom{\lambda_i}2$, this proves \eqref{dualorth}.

Let $F_\mu$ consist of the first $k$ rows of
$[\,A_\mu\mid Q_\mu\,]^{-1}$. In particular, $F_\mu A_\mu=I_k$
and $F_\mu Q_\mu=0$. Direct multiplication gives
\[
 \det\begin{pmatrix}F_\mu\\M\end{pmatrix}
 \det[\,A_\lambda\mid Q_\mu\,]
 =\det(F_\mu A_\lambda)\det(MQ_\mu).
\]
With $\lambda=\mu$, this yields $(-1)^Dq^{E+kD}\det\left(\begin{smallmatrix}F_\mu\\M\end{smallmatrix}\right)=\det(MQ_\mu)$. Taking $M$ with
$MQ_\mu=I_d$ and using \eqref{dualorth} gives
$\det(F_\mu A_\lambda)=\delta_{\mu,\lambda}$.
Hence the $\binom Nk$ functions $\det(FA_\lambda)$ form a basis of the
alternating multilinear forms in the $k$ rows of $F$. The two sides of
\eqref{pairing} agree at each $F_\mu$, which proves the lemma.
\end{proof}

For a tuple $z=(z_1,\ldots,z_m)$, write
$V(z)\coloneqq(z_i^r)_{1\le i\le m,\,0\le r<N}$.
For $z=(z_1,\ldots,z_k)$ and $w=(w_1,\ldots,w_d)$, define the symmetric polynomials
\[
 \mathcal F_\lambda(z)\coloneqq \frac{\det(V(z)A_\lambda)}{\Delta(z)},\qquad
 \mathcal Q_{\lambda'}(w)\coloneqq \frac{\det(V(w)Q_\lambda)}{\Delta(w)}.
\]
The polynomials $\mathcal F_\lambda(z)$ are linearly independent.
Indeed, the homogeneous component of highest degree in $\mathcal F_\lambda$ is
$(-1)^{|\lambda|}q^{\sum_i\binom{\lambda_i}2}s_\lambda(z)$,
where $s_\lambda$ is the Schur polynomial. To see this, we take the leading term of each column in \eqref{paircolumns} and apply the alternant formula for $s_\lambda$~\cite[Chapter~I, Section~3]{Macdonald1979}.
Taking $F=V(z)$ and $M=V(w)$ in \eqref{pairing} gives the finite
dual Cauchy identity
\begin{equation}\label{dualidentity}
 \sum_{\lambda\subseteq(d^k)}
 \mathcal F_\lambda(z)\mathcal Q_{\lambda'}(w)
 =(-1)^Dq^{E+kD}\prod_{i=1}^k\prod_{j=1}^d(w_j-z_i).
\end{equation}
Set $\mathbf w=(1,q^{-1},\ldots,q^{1-d})$. The $(a,j)$ entry of
$V(\mathbf w)Q_\lambda$, numbered from zero, is $q^{(j-a)(k-h_j)}P_j(q^{-a})$.
It vanishes for $a<j$ and equals $P_j(q^{-j})$ for $a=j$. Hence
\[
 \mathcal Q_{\lambda'}(\mathbf w)=
 \frac{\det[P_j(q^{-a})]_{0\le a,j<d}}{\Delta(\mathbf w)}
 =\prod_{j=0}^{d-1}(-1)^jq^{\binom j2}=(-1)^Dq^E,
\]
by the leading coefficients of $P_j$. It follows from \eqref{dualidentity} that
\begin{equation}\label{initialF}
 \sum_{\lambda\subseteq(d^k)}\mathcal F_\lambda(z)
 =q^{kD}\prod_{i=1}^k\prod_{a=0}^{d-1}(q^{-a}-z_i)
 =\prod_{i=1}^k(z_i;q)_d.
\end{equation}

For an arbitrary $k\times N$ matrix $F$, define the row vector
\begin{equation}\label{rhovec}
 \rho_k(F)\coloneqq \bigl(q^{-kD}\det(FA_\lambda)\bigr)_{\lambda\subseteq(d^k)}.
\end{equation}
In particular, $\rho_k(V(z))_\lambda=q^{-kD}\Delta(z)\mathcal F_\lambda(z)$.

\begin{theorem}\label{transfer}
For any $k\times N$ matrix $F$ we have
\begin{equation}\label{rowtransfer}
 \rho_k(F)T_k(y)=c_k\rho_k(FK_y).
\end{equation}
In particular, if $K_y^{(i)}$ denotes the operator in \eqref{canonicaloperator}
acting on $z_i$, then
\[
 \frac{c_k}{\Delta(z)}
 \left(\prod_{i=1}^k K_y^{(i)}\right)\bigl(\Delta(z)\mathcal F_\lambda(z)\bigr)
 =\sum_{\mu\subseteq(d^k)}T_{\mu,\lambda}(y)\mathcal F_\mu(z).
\]
\end{theorem}
\begin{proof}
For $k=0$, both identities follow from our convention that the empty determinant equals one.
Suppose that $k\ge1$. For fixed $\lambda$, multiply column $r+1$ of $K_y A_\lambda$
by $-q^{-r}$ for $0\le r<k$. The product of the column factors is $c_k$.
If $a=\lambda_{k-r}>0$, then \eqref{canonicaloperator} gives
\[
 -q^{-r}K_y(x^rf_a)
 \equiv x^r\left(f_{a+1}+yq^a\sum_{b=0}^a f_b\right)
 \pmod{x^kP_d(x)},
\]
since $\sum_{b=0}^a f_b=P_a$.

Suppose that $\lambda$ has $s$ zero parts. The first $s$ columns become
\[
 (1+y)x^r-x^{r+1}-yx^{r-1}\qquad(0\le r<s),
\]
where the last term is omitted for $r=0$. Write $[p_1,\ldots,p_s]$
for the determinant with first $s$ columns $Fp_1,\ldots,Fp_s$ and
the other columns fixed. For $s>0$ the contribution of these columns is
\[
 \sum_{m=0}^s(1+y+\cdots+y^m)
 [1,x,\ldots,x^{m-1},x^mf_1,\ldots,x^{s-1}f_1],
\]
where either of the two lists may be empty. In fact, on omitting $x^m$ from
$1,x,\ldots,x^s$, the coefficient of the remaining monomials in
increasing order is $(-1)^{s-m}b_m$. Here $b_m$ is the tridiagonal determinant
of order $m$ with main diagonal $1+y$ and adjacent diagonals $-1$ and $-y$.
Expansion along the last row gives $b_0=1$, $b_1=1+y$ and
$b_m=(1+y)b_{m-1}-yb_{m-2}$ for $m\ge2$. Thus $b_m=1+y+\cdots+y^m$,
and $f_1=-x$ accounts for the sign.

Read the subscripts $b_i$ of the chosen $f_{b_i}$ in the order of the parts of $\lambda$. If they do not form a partition, let
$i$ be the largest index for which $b_i<b_{i+1}=a$. Then $\lambda_i>0$ and $a\le\lambda_i+1$.
For fixed values of the other subscripts, all choices $0\le b_i<a$
have the same weight. By linearity in this column, summing over these choices replaces the column polynomial by
\[
 x^{k-i}\sum_{b=0}^{a-1}f_b(x)
 =x^{k-i}P_{a-1}(x)=-q^{1-a}x^{k-i-1}f_a(x),
\]
which is proportional to the polynomial in the adjacent column. Hence the sum of these determinants is zero. If $b_1=d+1$, then
$x^{k-1}f_{d+1}=-q^dx^kP_d$ vanishes modulo $x^kP_d$.
The remaining terms are indexed by $\mu\subseteq(d^k)$ and their
weights are exactly those in \eqref{partitionkernel}. This proves
\eqref{rowtransfer}. Taking $F=V(z)$ gives the second assertion by
linearity in the rows of the determinant.
\end{proof}

To evaluate the constant terms, we define $\overline H^c(v)$ by dividing row $a$ of $H^c(v)$ by $\psi_a(v)$ for $0\le a<d$.

\begin{lemma}\label{regularinitial}
The entries of $\overline H^c(v)$ belong to $\Rat(q)[[v]]$, and
\begin{equation}\label{evaluationinitial}
 \overline H^c_{a,r}(0)=q^{-ar}.
\end{equation}
For every $N\times d$ matrix $B$ over $\Rat(q)$ we have
\begin{equation}\label{regular}
 Z(v)\det(H^c(v)B)=
 \frac{\mathcal U_d(v)\det(\overline H^c(v)B)}
      {\Delta(X_0,\ldots,X_{d-1})}\in\Rat(q)[[v]].
\end{equation}
Under $v=Aq^d$, the series in \eqref{regular} belongs to
$q^{-b}\Rat[[q,A]]$ for some integer $b\ge0$ independent of the
power of $A$.
\end{lemma}
\begin{proof}
For $j=a+d\ell$, we have
\[
 \frac{\psi_j(v)}{\psi_a(v)}
 =v^{(k+1)\ell}q^{(k+1)(d\ell^2+(2a-d)\ell)}
 \frac{\delta_j(A)}{\delta_a(A)}.
\]
The quotient on the right is regular at $v=0$. Thus only finitely many $\ell$
contribute to each coefficient of $v$, and only $\ell=0$ contributes
to the constant term. Since $U_r^0(X)=X^r$, this proves
\eqref{evaluationinitial}. By the $q$-binomial theorem,
$(vq^a;q^2)_\infty^{-1}=\sum_{j\ge0}v^jq^{aj}/(q^2;q^2)_j$.
Thus \eqref{regular} follows from \eqref{normalizedminor} and
$\Delta(\mathbf w)\ne0$.

For $v=Aq^d$, we obtain
\[
\begin{aligned}
\frac{\psi_j(Aq^d)}{\psi_a(Aq^d)}
={}&(-1)^{j-a}A^{(k+1)\ell}
q^{(k+1)(d\ell^2+2a\ell)+\binom j2-\binom a2}\\
&\times\frac{1-Aq^{2j}}{1-Aq^{2a}}
\frac{(Aq^a;q)_{d\ell}}{(q^{a+1};q)_{d\ell}}.
\end{aligned}
\]

The factors in the second line have power series expansions in $\Rat[[q,A]]$.
The recurrence \eqref{Cheby} gives
\[
 U_r^A(q^{-j}+Aq^j)=q^{-rj}\sum_{u=0}^r A^u q^{2ju}.
\]
It follows that the least exponent of $q$ in the $\ell$th summand
of $\overline H^c_{a,r}(Aq^d)$ is bounded below by
\[
 (k+1)(d\ell^2+2a\ell)+\binom{a+d\ell}{2}-\binom a2-r(a+d\ell).
\]
This quadratic polynomial in $\ell$ has positive leading coefficient.
Moreover, $\mathcal U_d(Aq^d)$ belongs to $\Rat[[q,A]]$, and
\[
 X_b-X_a=q^{-b}(1-q^{b-a})(1-Aq^{a+b})\qquad(0\le a<b<d).
\]
The last two factors are units in $\Rat[[q,A]]$. The required bound now follows by expanding the determinant in \eqref{regular}.
\end{proof}
In the formulas relating $G(y)$ to the moments we take $v=yq^d$, so that $A=y$.
\begin{proposition}\label{actualfunctions}
For $k\ge0$, $d\ge1$ and $\lambda\subseteq(d^k)$, we have
\begin{equation}\label{stateformula}
 G_\lambda(y)=(-1)^Dq^{-E}Z(v)\det(H^c(v)Q_\lambda).
\end{equation}
More generally, for any $k\times N$ matrix $F$ over $\Rat(q)$,
\begin{equation}\label{momentformula}
 \rho_k(F)G(y)=Z(v)\det\begin{pmatrix} F\\ H^c(v)\end{pmatrix}.
\end{equation}
Both identities hold coefficientwise at $y=q$ and $y=q^2$.
\end{proposition}
\begin{proof}
Denote the right-hand side of \eqref{stateformula} by $L_\lambda(y)$
and let $L(y)$ be the column with these entries. By \eqref{pairing},
\begin{equation}\label{Lmoments}
 \rho_k(F)L(y)=Z(v)\det\begin{pmatrix}F\\H^c(v)\end{pmatrix}.
\end{equation}
Since $A=y$, it follows from \eqref{rowtransfer}, \eqref{Lmoments}
and \eqref{matrixshift} that
\begin{align*}
 \rho_k(F)T_k(y)L(yq^2)
 &=c_k Z(vq^2)\det\begin{pmatrix} F K_y\\ H^c(vq^2)\end{pmatrix}\\
 &=c_k Z(vq^2)\kappa(v)^d\det(R)\det(K_y)
   \det\begin{pmatrix} F\\ H^c(v)\end{pmatrix}\\
 &=\rho_k(F)L(y),
\end{align*}
where the last equality follows from \eqref{Zshift} of Lemma~\ref{scalareval}.
Taking $F=V(z)$ and comparing the coefficients of $\mathcal F_\mu(z)$
gives $L(y)=T_k(y)L(yq^2)$.

By \eqref{evaluationinitial}, $\overline H^c(0)=V(\mathbf w)$. Dividing the last $d$ rows in
\eqref{Lmoments} by the corresponding $\psi_a(v)$, cancelling these factors against those in $Z(v)$ and setting $v=0$,
we obtain
\[
 \sum_\lambda L_\lambda(0)\mathcal F_\lambda(z)
 =\frac{q^{kD}}{\Delta(z)\Delta(\mathbf w)}
 \det\begin{pmatrix}V(z)\\V(\mathbf w)\end{pmatrix}
 =\prod_{i=1}^k(z_i;q)_d.
\]
Here we have used $\mathcal U_d(0)=1$ and evaluated the Vandermonde determinant in the last step. By \eqref{initialF}, $L_\lambda(0)=1$ for all $\lambda$.
Proposition~\ref{prop:interval-recurrence}
now yields $L(y)=G(y)$ for $k\ge1$. For $k=0$, we have
$L(y)=L(yq^2)$ and $L(0)=1$, so $L(y)=1$.
This proves \eqref{stateformula} and \eqref{momentformula}.
By the bound in Lemma~\ref{regularinitial}, after either substitution only finitely many powers of $y$ contribute to each
coefficient of $q$. The same estimates apply to the rows of
$\overline H^c(v)$, so we may specialize the determinants row by row.
\end{proof}

\begin{corollary}\label{extremes}
Write $h_{\max}\coloneqq(k,\ldots,k)\in\mathcal S_{k,d}$. Then
\begin{equation}\label{maxminor}
 G_{h_{\max}}(y)=F_k^{(d)}(v),\qquad
 G_0(y)=q^{kD}Z(v)\det H^c_{*,\{k,\ldots,k+d-1\}}(v).
\end{equation}
For $k=0$ we have $Z(v)\det H^c(v)=1$.
\end{corollary}
\begin{proof}
For the rectangle $(d^k)$ and the empty partition, the columns of
$Q_\lambda$ are $P_j(x)$ and $q^{kj}x^kP_j(x)$, respectively.
The products of their leading coefficients are $(-1)^Dq^E$ and
$(-1)^Dq^{E+kD}$. Triangular column operations in \eqref{stateformula}
give \eqref{maxminor} by \eqref{leadingminor} for $k\ge1$.
For $k=0$, \eqref{momentformula} with no rows in $F$ gives the last
assertion, and both generating functions are one.
\end{proof}

When the bound on the weight of a chain is $H$, we use $H$ in place of $k$ in $T_k(y)$ and $\rho_k$. We shall write certain row vectors $\beta=(\beta_\lambda)_{\lambda\subseteq(d^H)}$ in the form $\beta=\gamma\rho_H(F)$, where $\gamma\ne0$ and the rows of $F$ are linear functionals on the polynomials of degree less than $H+d$.

For $R,m\ge0$, define the polynomial $D_R(t)$ and the linear functional $U_{R,m}$ by
\[
 D_R(t)\coloneqq \prod_{j=0}^{R-1}(1-q^{-j}t),\qquad
 U_{R,m}(x^r)\coloneqq [t^r]\frac{t^m}{D_R(t)}\quad(r\ge0).
\]

For a polynomial $p$ and an integer $m$, define $e_m^*(p)\coloneqq[x^m]p$. On polynomials of degree less than $H+d$, $e_m^*=0$ if $m<0$ or $m\ge H+d$. We also set $D_{-1}(t)=(1-qt)^{-1}$ and $U_{-1,m}=e_m^*-qe_{m+1}^*$.

Write $\mathbf e_\lambda^{(H)}$ for the unit row indexed by
$\lambda\subseteq(d^H)$. For $0\le R\le d$ and $c\ge0$, define
$\iota_{R,c}$ by linearity and
\[
 \iota_{R,c}(\mathbf e_\lambda^{(H)})
 =\mathbf e_{\lambda\cup(R^c)}^{(H+c)},
\]
where $\lambda\cup(R^c)$ is obtained by adjoining $c$ parts equal to
$R$ and arranging the $H+c$ parts in weakly decreasing order,
retaining zeros.

\begin{lemma}\label{lem:insertion}
Let $H,c,R$ be integers with $H,c\ge0$ and $0\le R\le d$.
Let $F$ be an $H\times(H+d)$
matrix of rank $H$. If $H>0$ and $R>0$, suppose that
$\rho_H(F)_\lambda=0$ whenever $\lambda_H\le R$.
Define $F'$ to be the matrix with rows $U_{R,R},\ldots,U_{R,R+c-1}$
followed by the rows of $F$ with $c$ zeros adjoined on the left. Then
\begin{equation}\label{adjoin}
 \iota_{R,c}\bigl(\rho_H(F)\bigr)
 =(-1)^{cR}q^{c[D-\binom R2]}\rho_{H+c}(F').
\end{equation}
\end{lemma}
\begin{proof}
It suffices to consider $c\ge1$. Suppose first that $H>0$ and $R>0$. Let $a_1<\cdots<a_H$ be the indices
of the columns of $F$ that do not lie in the span of the preceding columns. Set $\lambda_{H+1-i}=a_i-i+1$.
Since $i-1\le a_i\le d+i-1$ and the $a_i$ are strictly increasing,
$\lambda\subseteq(d^H)$. The $i$th column polynomial of $A_\lambda$
has degree $a_i$.
Consequently, the $i$th column of $FA_\lambda$ is a nonzero multiple
of column $a_i$ of $F$ plus a linear combination of the preceding
selected columns. Hence these columns are linearly independent and $\det(FA_\lambda)\ne0$. By hypothesis
$a_1=\lambda_H>R$, so the first $R+1$ columns of $F$ vanish.

For $\eta\subseteq(d^{H+c})$, write
$p_i=x^{i-1}f_{\eta_{H+c+1-i}}(x)$. The identity
$t^RP_R(1/t)=(-1)^Rq^{\binom R2}D_R(t)$ gives
\[
 U_{R,m}(x^a P_R)=(-1)^Rq^{\binom R2}\delta_{m,a+R}
 \qquad(a\ge0).
\]
Hence the first $c$ rows of $F'$ annihilate every multiple of
$x^cP_R$. If the smallest part of $\eta$ is less than $R$, then
$\deg p_1<R$ and the first column of $F'A_\eta$ is zero.
If the $c$th smallest part exceeds $R$, then $x^cP_R$ divides
$p_i$ for every $i\ge c$. In this case the first $c$ rows of
$F'A_\eta$ vanish outside the first $c-1$ columns.

It remains to consider $\eta=\lambda\cup(R^c)$ with every part
of $\lambda$ at least $R$. For $i\le c$, $\deg p_i\le R+c-1$.
The last $H$ rows of $F'$ annihilate these polynomials by the first paragraph when $R>0$ and by the $c$ initial zeros when $R=0$.
Since $p_{c+i}=x^c x^{i-1}f_{\lambda_{H+1-i}}$ for $1\le i\le H$,
the lower right block of $F'A_\eta$ is $FA_\lambda$.
The upper left block is upper triangular. Each diagonal entry is
$(-1)^Rq^{\binom R2}$, the leading coefficient of $f_R$. Hence
\[
 \det(F'A_\eta)=(-1)^{cR}q^{c\binom R2}\det(FA_\lambda).
\]
If $\lambda$ has a part less than $R$, then $\rho_H(F)_\lambda=0$
by hypothesis. Multiplication by the factors in \eqref{rhovec}
now gives \eqref{adjoin}.
\end{proof}

For the initial rectangle, let $F$ have rows $e_d^*,\ldots,e_{d+H-1}^*$. Then
\begin{equation}\label{rectangularrow}
 \rho_H(F)=(-1)^{Hd}\mathbf e_{(d^H)}^{(H)}.
\end{equation}
Indeed, unless $\lambda=(d^H)$, the first column polynomial of
$A_\lambda$ has degree less than $d$. For the rectangle the determinant
is the product of $H$ leading coefficients of $f_d$.

We now determine the action of $K_y$ on the linear functionals that occur in the three product formulas.
For $-1\le R\le d$, set $S_R=2H+d+R$. For $0\le m\le S_R$, define
\begin{equation}\label{rowdefinition}
 \begin{aligned}
 W_R(t)&\coloneqq \frac{D_d(t)}{D_R(t)}
          =\prod_{j=R}^{d-1}(1-q^{-j}t),\\
 F_{R,m}&\coloneqq U_{R,m}
       -(-1)^{d-R}q^{(d+R-1)(m-S_R/2)}U_{R,S_R-m}.
 \end{aligned}
\end{equation}
The exponent is an integer since either $S_R$ or $d+R-1$ is even.

For $d\le m<H+d$, we have $S_d-m\ge H+d+1$. Thus on polynomials of degree less than $H+d$,
\[
 F_{d,m}=U_{d,m}=\sum_{r=m}^{H+d-1}
 \left([t^{r-m}]\frac{1}{D_d(t)}\right)e_r^*.
\]
Since $D_d(0)=1$, the change from the rows $e_m^*$ to the rows $F_{d,m}$ in this range is upper triangular with diagonal entries one. Hence \eqref{rectangularrow} also holds with rows $F_{d,d},\ldots,F_{d,d+H-1}$.

From $x^dP_d(1/x)=(-1)^dq^D D_d(x)$ we obtain
\[
 U_{R,m}(x^HP_d)=(-1)^dq^D[t^{H+d-m}]W_R(t).
\]
The substitution $t\mapsto q^{d+R-1}/t$ reverses the order of the factors of $W_R$, giving
\[
 [t^{d-R-r}]W_R(t)=(-1)^{d-R}q^{(d+R-1)(r-(d-R)/2)}[t^r]W_R(t).
\]
Taking $r=H+d-m$ shows that $F_{R,m}(x^HP_d)=0$, including $R=-1$.

For $1\le R\le d$ and $0<m<S_R$, we claim that
\begin{equation}\label{rowshift}
 F_{R,m}K_{q^{1-R}}=q^{m-1}F_{R-2,m-1}.
\end{equation}
To see this, set $y=q^{1-R}$. Write $\alpha_r=U_{R,m}(x^r)$ for $r\ge0$ and
$\alpha_{-1}=0$. Since $\alpha_0=0$, applying $U_{R,m}$ to the
right-hand side of \eqref{canonicaloperator} for $p=x^r$ before
reduction modulo $x^HP_d(x)$ gives the generating function
\[
 \sum_{r\ge0}(qt)^r
 \bigl(\alpha_{r+1}-(1+y)\alpha_r+y\alpha_{r-1}\bigr)
 =\frac{q^{m-1}t^{m-1}(1-qt)(1-yqt)}{D_R(qt)}
 =\frac{q^{m-1}t^{m-1}}{D_{R-2}(t)},
\]
which is the generating function for $q^{m-1}U_{R-2,m-1}(x^r)$.
The same calculation applies to $S_R-m$. Since $S_{R-2}=S_R-2$ and
\[
 (d+R-1)(m-S_R/2)+S_R-2m=(d+R-3)(m-S_R/2),
\]
combining the two terms gives \eqref{rowshift}. In the last column,
reduction subtracts a multiple of $x^HP_d$, on which $F_{R,m}$ vanishes.

When the bound on the weight of a chain increases from $H$ to $H+c$, $S_R$ increases by $2c$.
Adjoining $c$ zeros on the left of $F_{R,m}$ therefore gives
$F_{R,m+c}$ at the new bound. For $R\ge0$ the $c$ new rows in Lemma~\ref{lem:insertion}
equal $F_{R,m}$ for $R\le m<R+c$, since $2(H+c)+d+R-m\ge H+c+d$.
For $R\ge1$ and a list of $H$ rows $F_{R,m}$ with $0<m<S_R$,
\eqref{rowtransfer} and
\eqref{rowshift} show that multiplication by $T_H(q^{1-R})$
replaces the rows by $F_{R-2,m-1}$ and contributes the factor
\begin{equation}\label{rowscalar}
 (-1)^H q^{\sum_m(m-1)-\binom H2}.
\end{equation}

For fractional powers we work in $\Rat((q^{1/e}))$, where $e$ is a common positive denominator of the exponents. In the bilateral sums below, positive quadratic growth of the exponents makes each coefficient a finite sum. We use the affine denominator and theta identities as formal series identities.

We now relate $G_{h_{\max}}$ to $G_0$ by a bijection which reverses inclusion of intervals.

\begin{theorem}\label{intervaltheorem}
For all integers $k,d\ge0$,
\begin{equation}\label{intervalidentity}
 E_{k,d}(y)=F_k^{(d)}(y).
\end{equation}
The equality holds in $\Rat(q)[[y]]$ and, under $y=zq$ or $y=zq^2$, coefficientwise in $\mathbb Z[z][[q]]$.
\end{theorem}
\begin{proof}
Suppose first that $k,d\ge1$. Corollary~\ref{extremes} and
Proposition~\ref{prop:interval-recurrence} give
$G_{h_{\max}}(y)=F_k^{(d)}(yq^d)$ and $G_0(y)=E_{k,d}(y)$, respectively.

To obtain $h_{\max}$ at $a=0$, prescribe $k$ copies of $[-1,d-1]$. An interval $[a,b]$ with $a\ge0$ is contained in this fixed interval if and only if $b<d$. Such an interval has multiplicity zero, since the prescribed copies alone have total multiplicity $k$. Every interval with $b\ge d$ is incomparable with $[-1,d-1]$. Thus $G_{h_{\max}}(y)$ counts precisely the multisets with $a\ge0$, $b\ge d$ and chain weights at most $k$.

The map
\[
 [a,b]\longmapsto[b-d,a]
\]
is a bijection from these intervals to all $[c,e]$ with $0\le c\le e\le c+d$. Its inverse is $[c,e]\mapsto[e,c+d]$. Indeed, $0\le b-d\le a$ and the length of the new interval is $d-(b-a)$. Since the bijection reverses inclusion and preserves multiplicities, it takes chains to chains of the same weight. The sum of the endpoints decreases by $d$ for every copy, giving
\begin{equation}\label{maxempty}
 G_{h_{\max}}(y)=G_0(yq^d).
\end{equation}

Combining \eqref{maxminor} and \eqref{maxempty}, and replacing $yq^d$ by $y$, proves
$E_{k,d}(y)=G_0(y)=F_k^{(d)}(y)$ for $k\ge1$ and $d\ge1$.

For $k=0$, both sums in \eqref{intervalidentity} equal one, since only the empty multiset and the empty partition occur.

For $d=0$, the intervals $[a,a]$ are pairwise incomparable, so each may occur independently up to $k$ times. We use the standard specialization $P_\mu(X;1)=m_\mu(X)$, where $m_\mu$ is the monomial symmetric function \cite[Chapter~III, Section~2]{Macdonald1979}, and the bounded-multiplicity generating function \cite[Chapter~1]{Andrews1976}. In our notation these give
\begin{equation}\label{dzeroproduct}
 \begin{split}
 E_{k,0}(y)&=\prod_{a\ge0}\sum_{r=0}^k(yq^{2a})^r\\
 &=\sum_{\lambda:\lambda_1\le k}y^{|\lambda|}m_{2\lambda}(\mathbf x_q)
 =F_k^{(0)}(y).
 \end{split}
\end{equation}
Summing the finite geometric series, we obtain the product $(y^{k+1};q^{2k+2})_\infty/(y;q^2)_\infty$.

This proves the identity in $\Rat(q)[[y]]$. For each power of $y$, both sides give formal power series in $q$ with nonnegative exponents and integer coefficients, each a finite sum. Under $y=zq$ or $y=zq^2$, only finitely many powers of $y$ contribute to the coefficient of a given power of $q$. Thus the specialized identities hold in $\mathbb Z[z][[q]]$ as claimed.
\end{proof}

We now consider the three arrays in
Section~\ref{sec:intro}. In
Sections~\ref{sec:Aproduct}--\ref{sec:CDbivariate}, number the rows from
the bottom by $r=0,\ldots,d$. To a cell in row $r$ with label $j$ we
associate the interval $[a,b]$ determined by $b-a=r$ and the expression
for $j$ below. The last column gives the parameters $a_i$ for the
product formulas.
\begin{equation}\label{arrayparameters}
 \begin{array}{c|ccc}
 \text{Type}& d & j & a_i\ (1\le i\le n)\\ \hline
 \mathrm A & 2n-1 & a+b+2 & \lambda_i+n-i+1\\
 \mathrm C & 2n   & a+b+1 & \lambda_i+n-i+1\\
 \mathrm D & 2n-2 & a+b+2 & \lambda_i+n-i+\tfrac12
 \end{array}
\end{equation}
The parity of $j$ in row $r$ ensures that $a$ and $b$ are integers.
Two cells in rows $r\le r'$ lie on a common path if and only if
$|j'-j|\le r'-r$, or equivalently, $a'\le a$ and $b'\ge b$.
Indeed, we first increase the label by one at each step and then decrease it by one at each step to reach $j'$. All labels are at least $-1$.
We join successive cells of a chain in this manner. Beyond either end, we increase the label by one at each step to obtain a full path.
Conversely, the intervals on a full path form a chain. Thus the path
inequalities are equivalent to the chain inequalities.

For a fixed left endpoint $a$, write $x_\ell=f_{a,a+\ell}$, with $x_\ell=0$
if the corresponding cell is absent. Since translating all intervals by the same integer preserves inclusion, Lemma~\ref{lem:lastpassage}
also applies when some left endpoints are negative. For a chain bound $H$
and the vectors $h,g$ at $a,a+1$, respectively, iteration of
\eqref{lastpassage} gives
\begin{equation}\label{Alocal}
 h_j+\sum_{\ell=0}^{j}x_\ell\le H\quad(0\le j\le d),\qquad
 g_t=\max_{t<j\le d}\Bigl(h_j+\sum_{\ell=t+1}^{j}x_\ell\Bigr)\quad(0\le t<d).
\end{equation}
In particular, $x_0$ occurs only in the inequalities on the left.

Suppose that $0\le R<d$ and $h_0=\cdots=h_{R+1}=H$.
Then \eqref{Alocal} forces $x_0=\cdots=x_{R+1}=0$.
Replace $x_R$ by $c$ and increase the bound to $H+c$.
For $j<R$ the inequalities still hold, and for $j\ge R$ both sides increase by $c$.
Thus removing the $c$ copies recovers precisely the original choices when
the other entries of lengths at most $R+1$ are prescribed to be zero.
For $t<R$, the term $j=R$ in the maximum is now $H+c$.
Hence $g_t$ increases from $H$ to $H+c$ for $t<R$ and is unchanged for $t\ge R$.

For each type, we first consider the cells with $a<0$. A free entry of
multiplicity $f$ at label $j$ contributes $q^{jf}$, and a fixed entry
has weight one. For each $\mu\subseteq(d^k)$ we sum the weights of the
admissible choices for which the vector at $a=0$ corresponds to $\mu$
under \eqref{eq:partition-indices}. Denote the resulting rows by
$\beta_{\mathbf k}^A$, $\beta_{\mathbf k}^C$ and $\beta_{\mathbf k}^D$,
respectively. For $d\ge1$, a copy of $[a,b]$ with $a\ge0$ has
weight $q^{a+b+2}$ in types A and D and $q^{a+b+1}$ in type C. Hence
\begin{equation}\label{boundaryseries}
 A_{\mathbf k}(1,q)=\beta_{\mathbf k}^A G(q^2),\quad
 C_{\mathbf k}(1,q)=\beta_{\mathbf k}^C G(q),\quad
 D_{\mathbf k}(1,q)=\beta_{\mathbf k}^D G(q^2),
\end{equation}
where $d$ in each factor is given by \eqref{arrayparameters}.
Since all free multiplicities may be zero, each row of generating functions is nonzero. Hence any matrix representing this row by \eqref{rhovec} has full row rank.

Throughout the proofs of the three product formulas, we write
\begin{equation}\label{productparams}
 L\coloneqq k+n,\qquad M\coloneqq k+1+\frac d2,\qquad
 y_i\coloneqq q^{a_i}\quad(1\le i\le n).
\end{equation}
For the row and column indices we use
\begin{equation}\label{boundaryindices}
 U\coloneqq\{k+i-1-\lambda_i:1\le i\le n\},\qquad
 T\coloneqq\{0,\ldots,L-1\}\setminus U.
\end{equation}
Since $k+i-1-\lambda_i=i-1+\sum_{j=0}^{i-1}k_j$, the elements of $T$
are the integers $t$ in the ranges
\begin{equation}\label{indexranges}
 i+\sum_{j=0}^{i-1}k_j\le t<i+\sum_{j=0}^{i}k_j
 \qquad(0\le i\le n).
\end{equation}
In particular, $|T|=k$ and $\sum T=\binom L2-\sum U=\binom k2+|\lambda|$.

\section{\texorpdfstring{Proofs of Conjectures~\ref*{conj:intro-A} and~\ref*{conj:intro-A-char}}{Proofs of Conjectures 1.1 and 1.2}}\label{sec:Aproduct}
For $n\ge1$, the character evaluation of KRTW \cite[Equation~(1.5) and Conjecture~1.3]{KRTW2026} shows that Conjecture~\ref{conj:intro-A-char} follows from Conjecture~\ref{conj:intro-A}. To prove the product formula, we evaluate the determinant in Proposition~\ref{actualfunctions} by means of an affine denominator identity.

We first describe the rows used in types A and D for $d\ge1$.
When the bound on the weight of a chain is $k$, we have $S_{-1}=2M-3$,
so \eqref{rowdefinition} gives
\begin{equation}\label{Afinalframe}
 F_{-1,m}=U_{-1,m}+(-1)^d q^{(d-2)(m-M+3/2)}U_{-1,2M-3-m}
 \qquad(0\le m\le L-2).
\end{equation}
We also set $F_{-1,-1}=-qe_0^*$. For $X\in\{\mathrm A,\mathrm D\}$,
use the corresponding value of $d$ in \eqref{arrayparameters} and define
the matrix $F_{\mathbf k}^X$ and the scalar $\gamma_{\mathbf k}^X$ by
\begin{equation}\label{Ablock}
 \begin{aligned}
 (F_{\mathbf k}^{X})_{t,*}
 &\coloneqq\begin{cases}
 e_t^*,&\text{if }t<k_0,\\
 F_{-1,t-1},&\text{if }t\ge k_0,
 \end{cases}\qquad t\in T,\\
 \gamma_{\mathbf k}^{X}
 &\coloneqq(-1)^{\sum_{i=1}^n(i-1)k_i}
 q^{kD-\sum_{i=1}^n\binom{i-1}{2}k_i}.
 \end{aligned}
\end{equation}
We arrange the rows in increasing order of $t$.

\begin{lemma}\label{Aframe}
For type A and $n\ge1$, we have
\begin{equation}\label{ABF}
 \beta_{\mathbf k}^{A}=\gamma_{\mathbf k}^{A}\rho_k(F_{\mathbf k}^{A}).
\end{equation}
\end{lemma}
\begin{proof}
By \eqref{arrayparameters}, the fixed entries in the type A array are
\begin{equation}\label{Afixed}
 k_0\text{ at }[-1,-1],\qquad k_i\text{ at }[-i-1,i-2]\quad(1\le i\le n).
\end{equation}

All other cells with nonpositive labels have multiplicity zero.
At $a=-n-1$, the fixed entry $k_n$ gives the partition $(d^{k_n})$ with the bound $k_n$. For $s=n,n-1,\ldots,2$, set $H=\lambda_s$, $R=2s-3$ and $c=k_{s-1}$. We shall see that for $a=-s$ we multiply the row by $T_H(q^{-R-1})$ and then adjoin $c$ parts equal to $R$. Every interval of positive multiplicity starting before $-s$ contains all later fixed intervals in \eqref{Afixed}. We may adjoin all the remaining fixed intervals to any chain of earlier intervals. Thus the original chain has weight at most $H$, and the fixed entries already included form a chain of weight $H$. Conversely, any choice satisfying this bound extends to an admissible array by setting the remaining free entries equal to zero.

At $a=-s$, each of the $H$ parts of the partition is at least $R+2$. By \eqref{Alocal}, $x_0=\cdots=x_{R+1}=0$ before the fixed entry is included. For $\ell\ge R+2$, each copy of an interval of length $\ell$ has weight $q^{\ell-R-1}=q^{\ell-2s+2}$. Inserting the fixed entry $x_R=c$ raises the bound to $H+c$. The new coordinates are $g'_t=g_t+c$ for $t<R$ and $g'_t=g_t$ for $t\ge R$. By \eqref{eq:partition-indices}, this adjoins $c$ parts equal to $R$. This gives the required lower bound at the next value of $s$. At $a=-1$, the bound is $k-k_0$ and $x_0=0$ before the fixed entry is included. A copy of an interval of length $\ell$ now has weight $q^\ell$, giving $T_{k-k_0}(1)$. Every other interval with $a<0$ and positive multiplicity contains $[-1,-1]$. Inserting $k_0$ copies raises the bound to $k$ without changing any $g_t$, thus adjoining $k_0$ zero parts. The same argument applies if $H=0$ or $c=0$.

We determine the rows and scalar in \eqref{ABF}.
By \eqref{rectangularrow} and the observation following \eqref{rowdefinition},
we start with the rows $F_{d,m}$, $d\le m<d+k_n$, and the factor $(-1)^{k_n}$.
Immediately before $a=-s$, $1\le s\le n$, the rows have the form
$F_{2s-1,m}$. For $i\ge s$, the $k_i$ consecutive indices start at
\begin{equation}\label{Aindices}
 \sum_{j=s}^{i-1}k_j+i+s-1.
\end{equation}

This holds for $s=n$. By \eqref{rowshift}, multiplication by
$T_H(q^{2-2s})$ decreases the first index $2s-1$ by two and the second index $m$ by one.
For $s\ge2$, each part of the resulting partition is at least $2s-2$, since \eqref{partitionkernel} shows that each part decreases by at most one.
Lemma~\ref{lem:insertion} with $R=2s-3$ therefore applies.
It increases each of the preceding indices by $k_{s-1}$ and introduces $k_{s-1}$
consecutive indices beginning at $2s-3$, as required.
The indices satisfy $0<m<S_{2s-1}/2$ before each multiplication,
by \eqref{Aindices} and $H=\lambda_s$.
After $s=1$ the rows are $F_{-1,m}$. Adjoining $k_0$ zero parts
introduces $e_0^*,\ldots,e_{k_0-1}^*$ and shifts the remaining
indices by $k_0$. By \eqref{indexranges}, these indices are precisely
$t-1$ for $t\in T$ with $t\ge k_0$, as in \eqref{Ablock}.

By \eqref{Aindices}, the exponent in \eqref{rowscalar} at $a=-s$
is $\sum_{i=s}^n(i+s-2)k_i$. For $1\le i<n$, adjoining $k_i$ parts
of size $2i-1$ and then multiplying by the next $i$ matrices gives
\[
 (-1)^{(i+1)k_i}
 q^{k_i[D-\binom{2i-1}2+3\binom i2]}
 =(-1)^{(i-1)k_i}q^{k_i[D-\binom{i-1}2]}.
\]
For $i=n$ the same formula follows from $2n-1=d$ and the initial
factor $(-1)^{k_n}$. Adjoining $k_0$ zeros contributes $q^{k_0D}$.
This proves \eqref{ABF}.
\end{proof}

For type A, \eqref{productparams} gives $M=L+\tfrac12$.
For $0\le a<n$, set $t_a=d/2-a$ and define
\[
 S_a(h)\coloneqq \sum_{r\in\mathbb Z}(-1)^r q^{M(t_a+dr)^2/d}
 \bigl(q^{h(t_a+dr)}-q^{-h(t_a+dr)}\bigr).
\]

\phantomsection\label{notation:ADsums}
For types A and D at $A=q^2$ and $h\in\tfrac12\mathbb Z$, define
\[
 \begin{aligned}
 c&\coloneqq \frac{q^{1-(k+1)/d}}{(1-q)(1-q^2)},\\
 R_a(h)&\coloneqq \mathbf1_{\{a=0\}}+
       \sum_{\substack{\ell>0\\\ell\equiv a\pmod d}}
       (-1)^\ell q^{M\ell^2/d}C_h(q^\ell) &&(0\le a<d),\\
 \mathcal T_a(h)&\coloneqq
       \sum_{\substack{\ell\in\mathbb Z\\\ell\equiv a\pmod d}}
       (-1)^\ell q^{M\ell^2/d}C_h(q^\ell) &&(0\le a<n).
 \end{aligned}
\]
The additional term in $R_0(h)$ is half the summand at $\ell=0$ and hence cancels when we take successive differences. Denote by $R_s$ the column with entries $R_a(s+\tfrac12)$ in the residue order $1,\ldots,d-1,0$.

\begin{lemma}\label{lem:Adeterminant}
For $n\ge1$, the type A generating function satisfies
\begin{equation}\label{Adeterminant}
 \begin{gathered}
 A_{\mathbf k}(1,q)=\frac{(-1)^n}{2(q;q)_\infty^n}
 q^{E_0+\sum_{i=1}^n(n-i+1/2)\lambda_i}
 \det\bigl[S_a(a_i)\bigr]_{\substack{0\le a<n\\1\le i\le n}},\\
 E_0=\frac{n(4n^2+2n-3-(4n+2)k)}{24}.
 \end{gathered}
\end{equation}
\end{lemma}
\begin{proof}
By \eqref{boundaryseries}, Lemma~\ref{Aframe} and \eqref{momentformula},
\begin{equation}\label{Amoment}
 A_{\mathbf k}(1,q)=\gamma_{\mathbf k}^{A}Z(q^{d+2})
 \det\begin{pmatrix}F_{\mathbf k}^{A}\\ H^c(q^{d+2})\end{pmatrix}.
\end{equation}
For both types A and D, take $y=q^2$ and set $\ell=j+1$. Then $u_{\ell-1}=q^\ell+q^{-\ell}$, and the factors in \eqref{Chebymoments} are
\begin{equation}\label{Aphysical}
 \psi_{\ell-1}=c(-1)^{\ell-1}q^{M\ell^2/d}
 (q^{-\ell}-q^\ell)(q^{-\ell/2}-q^{\ell/2}),\qquad X_{\ell-1}=q u_{\ell-1}.
\end{equation}

To see this, we cancel the common factors in \eqref{deltaj} and in the definition of $\psi_j$. The definition of $C_h$ gives
\[
 U_r^{q^2}(qu)=q^r U_r^1(u),\quad
 C_{1/2}(q^\ell)(u_{\ell-1}-2)U_r^1(u_{\ell-1})
 =C_{r+3/2}(q^\ell)-C_{r+1/2}(q^\ell).
\]

By \eqref{Aphysical},
\begin{equation}\label{AHmom}
 H^c_{*,r}=-c q^r(R_{r+1}-R_r),\qquad 0\le r<N.
\end{equation}

In type A, $d$ is odd. For $1\le a<d$, shifting the summation index by $d$ gives
\[
 R_a(h+2M)=-q^{-Md-dh}\left(R_a(h)-(-1)^a
  [q^{Ma^2/d+ha}+q^{M(d-a)^2/d+h(d-a)}]\right).
\]
For $a=0$, the constant term $1$ in $R_0$ cancels the boundary terms of the shifted sum. Since $R_a(-h)=R_a(h)$, taking $h=s+1/2-2M$ gives, for $s\ge L$,
\[
 R_s=-q^{d(L-s)}R_{2L-s}+v_s,
\]
where $(v_s)_0=0$ and, for $1\le a<d$,
\[
 (v_s)_a=(-1)^a\bigl(q^{Ma^2/d-(s+1/2)a}
                  +q^{M(d-a)^2/d-(s+1/2)(d-a)}\bigr).
\]

At $s=L$, we have $2R_L=v_L$. Since $d$ is odd, $(v_s)_{d-a}=-(v_s)_a$.
Write $\eta_a$ for the coordinate column for residue $a$ in the indicated order.
For types A and D, define
\begin{equation}\label{ADblocks}
 E\coloneqq[\,\eta_a-\eta_{d-a}\,]_{1\le a<d/2},\qquad
 J\coloneqq[\,R_0\ \cdots\ R_{L-1}\ E\,].
\end{equation}
The columns of $E$ have disjoint supports. For $v$ in their span, write
$[v]_E$ for the unique column satisfying $E[v]_E=v$. We use the same notation in type C for the corresponding matrix $E$.

In type A, $v_s$ belongs to the column space of $E$. The $N\times(N+1)$ matrix $\mathscr V$ has columns
\[
 \mathscr V_s\coloneqq
 \begin{cases}
  \binom{e_s}{0}, & 0\le s<L,\\[3pt]
  \binom{0}{[v_L]_E/2}, & s=L,\\[3pt]
  \binom{-q^{d(L-s)}e_{2L-s}}{[v_s]_E}, & L<s\le N.
 \end{cases}
\]

For both types A and D we take the successive differences
\begin{equation}\label{ADdifferences}
 \mathscr A_{*,r}\coloneqq \mathscr V_{r+1}-\mathscr V_r\qquad(0\le r<N).
\end{equation}
Since $R_s=J\mathscr V_s$, \eqref{AHmom} becomes
\begin{equation}\label{Afactor}
 H^c=-c J\mathscr A\diag(1,q,\ldots,q^{N-1}).
\end{equation}

For $0\le s<L$, taking successive differences in row $s$ of $\mathscr V$ gives
\begin{equation}\label{Arows}
 (q^r\mathscr A_{s,r})_{0\le r<N}=q^{s-1}F_{-1,s-1},
\end{equation}
by \eqref{Afinalframe}. The exponent of $q$ in the second term follows from
\[
 d(L-(2L-s))+(2L-s)-s=(d-2)(s-L).
\]

Adjoin a row of ones above $\mathscr V$ and, working from right to left, subtract each column from the next. Expansion along the first row gives $\det\begin{bmatrix}\mathbf1^T\\ \mathscr V\end{bmatrix}=\det\mathscr A$. Elimination of the first $L$ identity columns then gives $\det\mathscr A=(-1)^L\det B'$. Writing $w_0=1/2$ and $w_\ell=1$ for $\ell>0$, we have, for $0\le a,\ell<n$,
\[
 B'_{0\ell}=w_\ell(1+q^{-d\ell}),\quad
 B'_{a\ell}=w_\ell(-1)^a q^{-Ma(d-a)/d}
 (q^{-a\ell}+q^{-(d-a)\ell})\quad(1\le a<n).
\]

Factor $q^{-d\ell/2}$ from column $\ell$ and $(-1)^a q^{-Ma(d-a)/d}$ from row $a$. The remaining entries are $w_\ell(q^{\ell t_a}+q^{-\ell t_a})$. The even-orthogonal Vandermonde evaluation \cite[Lemma~2, Equation~(2.5)]{Krattenthaler1999}, with its constant column halved, gives
\begin{equation}\label{AdetA}
 \begin{gathered}
 \det\mathscr A=(-1)^Lq^{E_A}P_{\rm sm},\qquad
 E_A=-\frac{Mn(n-1)}3-\frac{n(n-1)(5n-1)}6,\\
 P_{\rm sm}=\prod_{0\le i<j<n}(1-q^{j-i})(1-q^{i+j+1}).
 \end{gathered}
\end{equation}

The three terms in the exponent of $q$ follow from
\[
 \begin{gathered}
 \sum_{a=1}^{n-1}a(d-a)=\frac{n(n-1)d}{3},\quad
 \frac d2\sum_{\ell=0}^{n-1}\ell=\frac{dn(n-1)}4,\\
 \sum_{a<b}(d/2-a)=\frac{n(n-1)(4n+1)}{12}.
 \end{gathered}
\]
Since each factor in $P_{\rm sm}$ is nonzero, $\mathscr A$ is invertible even when $n=1$.

In type A, \eqref{boundaryindices} gives $U=\{L-a_i:1\le i\le n\}$.
For both types A and D, the first $k_0$ rows $F_{-1,t-1}$, $0\le t<k_0$,
vanish outside the first $k_0$ columns. Indeed, by \eqref{Afinalframe},
they are $-qe_0^*$ for $t=0$ and $e_{t-1}^*-qe_t^*$ for $1\le t<k_0$.
The corresponding minor is $(-q)^{k_0}$. Hence
\begin{equation}\label{AT}
 \rho_k(F_{\mathbf k}^{X})=(-q)^{-k_0}\rho_k\bigl((F_{-1,t-1})_{t\in T}\bigr),
 \qquad X\in\{\mathrm A,\mathrm D\}.
\end{equation}

Substituting \eqref{Afactor}, \eqref{Arows} and \eqref{AT} into
\eqref{Amoment} and expanding along the selected coordinate rows gives
\begin{equation}\label{Acontract}
 \begin{aligned}
 A_{\mathbf k}(1,q)={}&Z(q^{d+2})(-c)^d \gamma_{\mathbf k}^{A}(-q)^{-k_0}
 q^{k-\sum T+\binom N2}\det\mathscr A\,
 (-1)^{\sum T-\binom k2}\det[R_U,E].
 \end{aligned}
\end{equation}

The sign $(-1)^{\sum T-\binom k2}$ is the Laplace sign in \eqref{Hodgesign}, since the rows of $F_{\mathbf k}^{A}$ precede the rows of $H^c$.

The change from the residue rows $1,\ldots,d-1,0$ to the sums $\mathcal T_0(h)=2R_0(h)$ and $\mathcal T_a(h)=R_a(h)+R_{d-a}(h)$ followed by the differences $R_a(h)-R_{d-a}(h)$ has determinant $(-1)^{\binom n2}2^n$. It sends $E$ to $\binom{0}{2I_{n-1}}$. Consequently
\begin{equation}\label{Afalsecancel}
 \det[R_U,E]=\frac{(-1)^{\binom n2}}2
 \det\bigl[\mathcal T_a(M-a_i)\bigr]_{\substack{0\le a<n\\1\le i\le n}}.
\end{equation}
Here $R_U$ consists of the columns $R_s$ for $s\in U$ in increasing order. Expanding along the last $n-1$ columns, we obtain the factor $1/2$.

Completing the square in the two terms of $\mathcal T_a(M-h)$ shifts the summation indices by $d/2$ and $-d/2$, respectively. The shifted residue classes differ by one period $d$, which changes the sign $(-1)^r$. Reflecting the summation indices gives
\begin{equation}\label{Ahalfperiod}
 \mathcal T_a(M-h)=(-1)^{a+1}q^{-Md/4+hd/2}S_a(h).
\end{equation}
Hence the total sign in \eqref{Afalsecancel} and \eqref{Ahalfperiod} is $(-1)^n$, and the scalar factor is $1/2$.

Substituting \eqref{Aphysical} into \eqref{normalizedminor} at $v=q^{d+2}$ gives
\begin{equation}\label{AZscalar}
 \begin{aligned}
 Z(q^{d+2})c^d&=(-1)^{n-1}\mathcal U_d(q^{d+2})
 \frac{q^{-D-\frac Md\sum_{\ell=1}^d\ell^2-E_D}}{P_{\rm den}},\\
 E_D&=-\frac{d(d+1)(d-1)}3-\frac{3d(d+1)}4,\\
 P_{\rm den}&=\prod_{1\le i<j\le d}(1-q^{j-i})(1-q^{i+j})
 \prod_{\ell=1}^d(1-q^\ell)(1-q^{2\ell}).
 \end{aligned}
\end{equation}

To see this, use $X_{\ell-1}=qu_{\ell-1}$ and, for $1\le i<j\le d$ and $1\le\ell\le d$, factor
\[
 u_{j-1}-u_{i-1}=q^{-j}(1-q^{j-i})(1-q^{i+j}),\quad
 C_{1/2}(q^\ell)(u_{\ell-1}-2)=q^{-3\ell/2}(1-q^\ell)(1-q^{2\ell}).
\]
The finite products satisfy
\begin{equation}\label{Afinprod}
 \frac{P_{\rm den}}{P_{\rm sm}}=(q;q)_\infty^n\,\mathcal U_d(q^{d+2})
 =\prod_{b=2n+1}^{4n}\ \prod_{\substack{0<r<b\\r\equiv b\pmod 2}}(1-q^r).
\end{equation}

Indeed, the multiplicity of $1-q^r$ in $P_{\rm sm}$ is $\max(0,n-\lceil r/2\rceil)$. The multiplicity in $P_{\rm den}$ is $d-\lfloor r/2\rfloor+\mathbf1_{r\text{ even}}$ for $1\le r\le d$ and $d+1-\lceil r/2\rceil$ for $d+1\le r\le2d+2$. Their difference is $n$ for $1\le r\le2n$ and $2n-\lceil r/2\rceil$ for $2n+1\le r\le4n$, exactly the multiplicity in the last product.

Substituting \eqref{AdetA}, \eqref{Afalsecancel}, \eqref{Ahalfperiod}, \eqref{AZscalar} and \eqref{Afinprod} into \eqref{Acontract}, we collect the signs and the powers of $q$. The exponents of $-1$ preceding \eqref{Afalsecancel} satisfy
\[
 (n-1)+d+\sum_{i=1}^n(i-1)k_i+k_0+L+|\lambda|\equiv0\pmod2,
\]
since $\sum_{i=1}^n(i-1)k_i=|\lambda|-k+k_0$. For $\lambda=0$ the exponent is
\[
 kD-\binom k2+\binom N2-D-\frac{M(d+1)(2d+1)}6
 +E_A-E_D+\frac{dn(n+1)}4-\frac{nMd}4=E_0.
\]

For arbitrary $\mathbf k$, the change in the exponent is
\[
 -\sum_{i=1}^n\binom{i-1}{2}k_i+(k-k_0)+(n-3/2)|\lambda|
 =\sum_{i=1}^n(n-i+1/2)\lambda_i.
\]
This proves \eqref{Adeterminant}.
\end{proof}

\begin{proof}[Proof of Conjecture~\ref{conj:intro-A}]
For $n=0$, there are no colours and both sides equal one. For $n=1$ and $k\ge1$, the result is Gordon's identity \eqref{eq:intro-gordon} with $a=k_1$ \cite{Gordon1961}. For $n=1$ and $k=0$, only the empty partition contributes. We may therefore assume that $n\ge2$. We use the following form of Macdonald's $B_n^{(1)}$
denominator identity~\cite{Macdonald1972}, as in~\cite[Equation~(3.28)]{GOW2016} and~\cite[Appendix~A]{KRTW2026}.
Expanding the $B_n$ determinant of Rosengren and Schlosser
\cite[Proposition~6.1]{RosSch2006} by Jacobi's triple product gives
\begin{equation}\label{ABdenominator}
 \begin{aligned}
 &\sum_{r\in\mathbb Z^n}
 \det\bigl[y_i^{dr_j+j-n}-y_i^{-dr_j+n-j+1}\bigr]_{1\le i,j\le n}
 \prod_{j=1}^n(-1)^{r_j}q^{Mr_j(dr_j-2t_{j-1})}
 \prod_{i=1}^n y_i^{n-i}\\
 &\qquad=2(q^{2M};q^{2M})_\infty^n\prod_{i=1}^n\theta(y_i;q^{2M})
 \prod_{1\le i<j\le n}\theta(y_i/y_j,y_iy_j;q^{2M}).
 \end{aligned}
\end{equation}

Replacing $r_j$ by $-r_j$ changes the $(i,j)$ entry of the determinant to
\[
 -y_i^{1/2}\bigl(y_i^{dr_j+t_{j-1}}-y_i^{-dr_j-t_{j-1}}\bigr),
\]
and the exponent of $q$ in the $j$th factor to $Mr_j(dr_j+2t_{j-1})$.
Completing the square and using multilinearity, we obtain for the left-hand side of \eqref{ABdenominator}
\[
 (-1)^nq^{\sum_i a_i(n-i+1/2)-\frac Md\sum_{a=0}^{n-1}t_a^2}
 \det\bigl[S_a(a_i)\bigr]_{\substack{0\le a<n\\1\le i\le n}}.
\]

The rows occur in decreasing order of the $t_a$. Since
\[
 \sum_{a=0}^{n-1}t_a^2=\frac{n(4n^2-1)}{12},\qquad
 E_0+\sum_i(n-i+1/2)\lambda_i
 =\sum_i a_i(n-i+1/2)-\frac Md\sum_a t_a^2,
\]
substitution of \eqref{ABdenominator} into \eqref{Adeterminant} gives
\[
 A_{\mathbf k}(1,q)=\frac{(q^{2M};q^{2M})_\infty^n}{(q;q)_\infty^n}
 \prod_{i=1}^n\theta(q^{a_i};q^{2M})
 \prod_{1\le i<j\le n}\theta(q^{a_i-a_j},q^{a_i+a_j};q^{2M}).
\]
Since $2M=2k+2n+1$, this is \eqref{eq:intro-A}. When $k=0$,
\eqref{Amoment} reduces to $Z(q^{d+2})\det H^c(q^{d+2})=1$
by Corollary~\ref{extremes}.
\end{proof}

\section{\texorpdfstring{Proof of Conjecture~\ref*{conj:intro-A-HL}}{Proof of Conjecture 1.3}}\label{sec:Abivariate}
\begin{proof}[Proof of Conjecture~\ref{conj:intro-A-HL}]
Let $n\ge1$. By \eqref{arrayparameters}, the fixed entry $k$ for the type A boundary vector $(k,0^n)$ occurs at $[-1,-1]$. Every interval with positive label and $a<0$ contains this point and hence has multiplicity zero. For $a\ge0$, only the bound on the weight of each chain remains. Since $zq^j=(zq^2)q^{a+b}$, it follows that
\[
 A_{k,0^n}(z,q)=E_{k,d}(zq^2)=F_k^{(d)}(zq^2),
\]
where we have used Theorem~\ref{intervaltheorem}. This proves the second identity. The relation following Conjecture~\ref{conj:intro-A-HL} gives $A_{0^n,k}(zq,q)=F_k^{(d)}(zq^2)$. On comparing coefficients of $z^r$ and cancelling $q^r$ for each $r\ge0$, we obtain
$A_{0^n,k}(z,q)=F_k^{(d)}(zq)$, as required.
\end{proof}

\section{\texorpdfstring{Proof of Conjecture~\ref*{conj:intro-C}}{Proof of Conjecture 1.4}}\label{sec:Cproduct}
Ding's proof of Conjecture~\ref{conj:intro-C} for $n\ge1$ uses a basis of
the corresponding highest-weight module \cite[Theorem~3]{Ding2026}.
We use the determinantal expression for the generating function and the $C_n^\vee$ theta determinant of Rosengren and Schlosser
\cite[Proposition~6.1]{RosSch2006}. In the next two lemmas we assume
$n\ge1$ and use the type C parameters in \eqref{arrayparameters} and
\eqref{productparams}. In particular, $M=L+1$.

\begin{lemma}\label{lem:Cframe}
For $m\in T$ in increasing order, define the rows of $F_{\mathbf k}^C$ by
\begin{equation}\label{Cframe}
 (F_{\mathbf k}^C)_{m,*}\coloneqq F_{0,m}
 =e_m^*-q^{(d-1)(m-M+1)}e_{2M-2-m}^*,\qquad m\in T.
\end{equation}
Then $\beta_{\mathbf k}^C=\gamma_{\mathbf k}^C\rho_k(F_{\mathbf k}^C)$, where
\begin{equation}\label{Cscalar}
 \gamma_{\mathbf k}^{C}=(-1)^{\sum_i i k_i}q^{kD-\sum_i\binom i2 k_i}.
\end{equation}
\end{lemma}

\begin{proof}
By \eqref{arrayparameters}, the fixed entry $k_i$ occurs at $[-i-1,i-1]$ for $0\le i\le n$.

At $a=-n-1$, the fixed entry $k_n$ gives the partition $(d^{k_n})$ with bound $k_n$. For $s=n,n-1,\ldots,1$, consider $a=-s$. Each interval of positive multiplicity starting before $-s$ has right endpoint at least $s-1$, whereas the fixed interval at $-s$ has right endpoint $s-2$. Thus each earlier interval contains all remaining fixed intervals. In an admissible array the maximum chain weight among the earlier intervals is $H=\lambda_s$, attained by the fixed entries. Set $R=2s-2$. Each of the $H$ parts is at least $R+2$, so \eqref{Alocal} forces $x_0=\cdots=x_{R+1}=0$ before we insert the fixed entry. Each copy of a free interval of length $\ell$ contributes $q^{\ell-R-1}$, giving $T_H(q^{-R-1})$. Inserting $x_R=k_{s-1}$ increases $g_t$ by $k_{s-1}$ for $t<R$ and leaves all other coordinates unchanged. We thus adjoin $k_{s-1}$ parts equal to $R$, allowing $R=0$. Removing this entry recovers the choice with bound $H$, also when $H=0$.

By \eqref{rectangularrow} and the observation following \eqref{rowdefinition},
we start with the rows $F_{d,m}$, $d\le m<d+k_n$, and the scalar factor one. Before $a=-s$, the rows have
the form $F_{2s,m}$. For $i\ge s$, the $k_i$ consecutive indices begin
at $\sum_{j=s}^{i-1}k_j+i+s$. For the induction step, we apply
\eqref{rowshift} with $R=2s$ and then adjoin $k_{s-1}$ parts of
size $2s-2$. The indices before multiplication satisfy $0<m<S_{2s}/2$.
After multiplication all parts are at least $2s-1$ by
\eqref{partitionkernel}, so Lemma~\ref{lem:insertion} applies.
Each original index decreases by one and then increases by $k_{s-1}$.
The new indices begin at $2s-2$. After $s=1$ we obtain $F_{0,m}$
at bound $k$, with $m$ in the ranges \eqref{indexranges}, as in \eqref{Cframe}.

The exponent of $q$ in \eqref{rowscalar} at $a=-s$ is
$\sum_{i=s}^n(i+s-1)k_i$. For $0\le i\le n$, the factor arising
from the $k_i$ rows is therefore
\[
 (-1)^{ik_i}q^{k_i[D-\binom{2i}2+(3i^2-i)/2]}
 =(-1)^{ik_i}q^{k_i[D-\binom i2]}.
\]
Here $2n=d$, so the initial factor for $i=n$ is one.
Multiplying these factors, we obtain \eqref{Cscalar}.
\end{proof}

For $0\le a<d$, write $\tau_a=a+\tfrac12$. In type C we use the sums
\[\mathcal T^{C}_a(h)\coloneqq \sum_{\ell\in \tau_a+d\mathbb Z}(-1)^{\ell-1/2}q^{M\ell^2/d}(q^{h\ell}-q^{-h\ell}),\quad 0\le a<n.\]
\begin{lemma}\label{lem:Cbilateral}
The generating function for admissible partitions of type C satisfies
\begin{equation}\label{Cbilateral}
 \begin{gathered}
 C_{\mathbf k}(1,q)=\frac{(-1)^nq^{E_0+\sum_i(n-i+1/2)\lambda_i}}{(q;q)_\infty^n(q;q^2)_\infty}\det\bigl[\mathcal T^{C}_a(a_i)\bigr]_{\substack{0\le a<n\\1\le i\le n}},\\
 E_0=\frac{4n^3+2n^2-n+1-(4n^2-1)k}{24}.
 \end{gathered}
\end{equation}
\end{lemma}
\begin{proof}
By \eqref{boundaryseries}, Lemma~\ref{lem:Cframe} and \eqref{momentformula},
\[
 C_{\mathbf k}(1,q)=\gamma_{\mathbf k}^{C}Z(q^{d+1})
 \det\begin{pmatrix}F_{\mathbf k}^{C}\\H^c(q^{d+1})\end{pmatrix}.
\]

Setting $\ell=j+\tfrac12$ and $A=q$ in \eqref{deltaj} and \eqref{Chebymoments}, we obtain
\[\psi_j=c_C(-1)^jq^{M\ell^2/d}(q^{-\ell}-q^\ell),\quad c_C=\frac{q^{3/8-(k+1)/(4d)}}{1-q},\quad X_j=q^{1/2}(q^\ell+q^{-\ell}).\]

Here the common $q$-shifted factorials cancel. The identity
\[(q^\ell-q^{-\ell})U_r^1(q^\ell+q^{-\ell})=q^{(r+1)\ell}-q^{-(r+1)\ell}\]
and the scaling relation $U_r^q(q^{1/2}u)=q^{r/2}U_r^1(u)$ give the columns of \eqref{Chebymoments} in the form
\[
 H^c_{*,r}=-c_Cq^{r/2}R^{C}_{r+1},\qquad R^{C}_h\coloneqq (R^{C}_a(h))_{a=0}^{d-1},
\]
where
\[
 R^{C}_a(h)\coloneqq \sum_{\substack{\ell\in \tau_a+d\mathbb Z\\\ell>0}}(-1)^{\ell-1/2}q^{M\ell^2/d}(q^{h\ell}-q^{-h\ell}).
\]

Shifting the summation index by $d$ and using $R^{C}_{-h}=-R^{C}_h$ gives, for $h\ge M$,
\[R^{C}_h=-q^{d(M-h)}R^{C}_{2M-h}+v_h,\quad (v_h)_a=(-1)^{a+1}\left(q^{M(d-\tau_a)^2/d-h(d-\tau_a)}+q^{M\tau_a^2/d-h\tau_a}\right).\]
At $h=M$ we have $2R^{C}_M=v_M$. Each $v_h$ changes sign under $a\mapsto d-1-a$. Let $E$ have columns $\eta_a-\eta_{d-1-a}$ for $0\le a<n$, and set $J=[R^{C}_1\ \cdots\ R^{C}_{M-1}\ E]$. Index the first $M-1$ coordinates by $1,\ldots,M-1$. Define the $N\times N$ matrix $\mathscr A$ by its columns
\[
 \mathscr A_{*,h-1}\coloneqq
 \begin{cases}
  \binom{e_h}{0}, & 1\le h<M,\\[3pt]
  \binom{0}{[v_M]_E/2}, & h=M,\\[3pt]
  \binom{-q^{d(M-h)}e_{2M-h}}{[v_h]_E}, & M<h\le N.
 \end{cases}
\]
It follows that
\[H^c=-c_CJ\mathscr A\operatorname{diag}(q^{r/2})_{0\le r<N}.\]

For $0\le m<M-1$, the row indexed by $h=m+1$ in the product of the last two factors is exactly $q^{m/2}F_{0,m}$ from \eqref{Cframe}. The first $M-1$ columns of $\mathscr A$ coincide with those of the identity matrix. For the remaining block we have
\[(v_{M+\ell})_a=-(-1)^a q^{-M\tau_a(d-\tau_a)/d}q^{-n\ell}\bigl(q^{(n-\tau_a)\ell}+q^{-(n-\tau_a)\ell}\bigr),\]
where the column at $\ell=0$ is divided by two. Factoring the indicated terms out of the rows and columns and applying the even-orthogonal Vandermonde evaluation \cite[Lemma~2, Equation~(2.5)]{Krattenthaler1999} at $x_a=q^{n-\tau_a}$ gives
\[
 \begin{split}
 \det\mathscr A &=(-1)^nq^{E_A}P_{\rm sm},\\
 E_A&=-\frac{M(8n^2+1)}{24}-\frac{n^2(n-1)}2-\frac{n(n-1)(4n+1)}{12}.
 \end{split}
\]
Here $P_{\rm sm}$ is the product in \eqref{AdetA}. In particular, $\mathscr A$ is nonsingular even for $n=1$.

In type C, the elements of $U$ in \eqref{boundaryindices} are $M-a_i-1$ for $1\le i\le n$, in increasing order. Since $h=m+1$, the corresponding columns of $J$ are $R^{C}_{M-a_i}$. Laplace expansion along the rows of $F_{\mathbf k}^{C}$, with the sign in \eqref{Hodgesign}, gives
\[
 \begin{aligned}
 C_{\mathbf k}(1,q)
 ={}&Z(q^{d+1})c_C^d\gamma_{\mathbf k}^{C}q^{[\binom N2-\sum T]/2}\\
 &\times\det\mathscr A\,(-1)^{\sum T-\binom k2}\det[R^{C}_{M-a_i},E],
 \end{aligned}
\]
with the columns $R^{C}_{M-a_i}$ in the order $i=1,\ldots,n$. Replace rows $a$ and $d-1-a$ by their sum and difference, taking all sums first. The determinant of this row transformation is $(-1)^{\binom{n+1}2}2^n$, and $E$ becomes $\binom{0}{2I_n}$.

Thus
\[\det[R^{C}_{M-a_i},E]=(-1)^{\binom{n+1}2}\det\bigl[\mathcal T^{C}_a(M-a_i)\bigr]_{\substack{0\le a<n\\1\le i\le n}},\]
with $\mathcal T^{C}_a$ as above. Shifting the half-integer summation index by $n$ and replacing $a$ by $n-1-a$ gives
\[\mathcal T^{C}_a(M-h)=(-1)^{n+1}q^{-Mn/2+hn}\mathcal T^{C}_{n-1-a}(h),\]
so the determinant is multiplied by $(-1)^{\binom n2}q^{n\sum_i a_i-n^2M/2}$.

Substitution in \eqref{normalizedminor} gives
\[Z(q^{d+1})c_C^d=(-1)^n\frac{\mathcal U_d(q^{d+1})q^{E_Z}}{P_{\rm den}^{C}},\quad E_Z=-\frac D2-\frac{M(4d^2-1)}{12}+\frac{d^2}2+\frac{d(d-1)(4d+1)}{12},\]
\[P_{\rm den}^{C}=\prod_{0\le i<j<d}(1-q^{j-i})(1-q^{i+j+1})\prod_{j=0}^{d-1}(1-q^{2j+1}).\]
Using the product for $\mathcal U_d$ in \eqref{Ud} and comparing the multiplicities of the factors $1-q^r$, we obtain
\[\frac{P_{\rm den}^{C}}{P_{\rm sm}}=(q;q)_\infty^n(q;q^2)_\infty \mathcal U_d(q^{d+1})
=\prod_{b=2n+1}^{4n+1}\prod_{\substack{0<r<b\\r\equiv b\pmod 2}}(1-q^r).\]

Indeed, the difference between the multiplicities of $1-q^r$ in $P_{\rm den}^{C}$ and $P_{\rm sm}$ is $n+\mathbf1_{r\text{ odd}}$ for $1\le r\le2n$ and $2n-\lfloor r/2\rfloor$ for $2n<r\le4n$. The part of the exponent independent of $\lambda$ is
\[kD+\frac{\binom N2-\binom k2}{2}+E_Z+E_A-\frac{n^2k}{2}=E_0.\]

Taking sums and differences of the residue rows and then reversing their order gives the sign $(-1)^n$. The signs of $Z(q^{d+1})c_C^d$ and $\det\mathscr A$ are both $(-1)^n$ and cancel. The sign of $\gamma_{\mathbf k}^{C}$ and the sign in the complementary-minor expansion are both $(-1)^{|\lambda|}$ and also cancel. The remaining exponent is $-\sum_i\binom i2k_i+(n-\tfrac12)|\lambda|=\sum_i(n-i+\tfrac12)\lambda_i$. This proves \eqref{Cbilateral}.
\end{proof}

\begin{proof}[Proof of Conjecture~\ref{conj:intro-C}]
For $n=0$, the result is the one-row product of KRTW
\cite[Section~4.1, Equation~(4.1)]{KRTW2026}, recorded in
\eqref{Czerocase} at $z=1$.
Suppose that $n\ge1$.
By Lemma~\ref{lem:Cbilateral}, it remains to evaluate the determinant in \eqref{Cbilateral}. Define the $n\times n$ matrix $\mathscr M$ by
\[
 \mathscr M_{ij}\coloneqq \sum_{r\in\mathbb Z}q^{2Mr(nr+\tau_{n-j})}
 \bigl(y_i^{\tau_{n-j}+dr}-y_i^{-\tau_{n-j}-dr}\bigr).
\]

In the $C_n^\vee$ determinant of Rosengren and Schlosser
\cite[Proposition~6.1]{RosSch2006}, set $p=q^{2M}$ and multiply row $i$ by
$-y_i^{-1/2}(q^{4Mn};q^{4Mn})_\infty$. Applying Jacobi's triple product and then making the substitution $r\mapsto-r$ gives
\begin{equation}\label{Cthetaeval}
 \begin{aligned}
 \det\mathscr M
 &=(-1)^n(q^M;q^{2M})_\infty(q^{2M};q^{2M})_\infty^n
 \prod_{i=1}^n y_i^{-\tau_{n-i}}\theta(y_i;q^M)\\
 &\quad\times\prod_{1\le i<j\le n}\theta(y_i/y_j,y_iy_j;q^{2M}).
 \end{aligned}
\end{equation}
By \eqref{productparams}, completing the square gives $\mathscr M_{ij}=(-1)^{n-j}q^{-M\tau_{n-j}^2/d}\mathcal T^{C}_{n-j}(a_i)$. Reversing the order of the residues introduces the sign $(-1)^{\binom n2}$, which cancels the product of the column signs. Since
\[
 E_0+\sum_{i=1}^n \tau_{n-i}\lambda_i
 =\sum_{i=1}^n a_i \tau_{n-i}-\frac{M}{d}\sum_{i=1}^n \tau_{n-i}^2,
\]
substitution of \eqref{Cthetaeval} into \eqref{Cbilateral} gives \eqref{eq:intro-C}.

When $k=0$ we have $Z(q^{d+1})\det H^c(q^{d+1})=1$ by
Corollary~\ref{extremes}.
\end{proof}

\section{\texorpdfstring{Proofs of Conjectures~\ref*{conj:intro-D} and~\ref*{conj:intro-D-char}}{Proofs of Conjectures 1.5 and 1.6}}\label{sec:Dproduct}
KRTW \cite[Proposition~A.2 and Conjecture~4.3]{KRTW2026} showed that Conjectures~\ref{conj:intro-D} and~\ref{conj:intro-D-char} are equivalent for $n\ge2$. We determine the contribution of the fixed entries and then evaluate the determinant. In the next two lemmas we assume $n\ge2$ and use the type D parameters in \eqref{arrayparameters} and \eqref{productparams}. In this case $M=L$.

\begin{lemma}\label{lem:Dframe}
For $F_{\mathbf k}^{D}$ and $\gamma_{\mathbf k}^{D}$ as in \eqref{Ablock}, we have
\begin{equation}\label{Dframe}
 \beta_{\mathbf k}^{D}=\gamma_{\mathbf k}^{D}\rho_k(F_{\mathbf k}^{D}).
\end{equation}
\end{lemma}

\begin{proof}
By \eqref{arrayparameters}, the fixed entries are $k_0$ at $[-1,-1]$,
$k_i$ at $[-i-1,i-2]$ for $1\le i<n$, and $k_n$ at $[-n,n-2]$.
These fixed intervals form a chain under inclusion.

For $a=-s<0$, the intervals with positive labels satisfy $s-1\le b\le d-s$ and have weight $q^{a+b+2}$ per copy. At $a=-n$, the only entries that can be nonzero are $k_n$ and $k_{n-1}$ at lengths $d$ and $d-1$, respectively. They give the partition $(d^{k_n},(d-1)^{k_{n-1}})$ with bound $k_n+k_{n-1}$. For $1\le s<n$, each interval of positive multiplicity starting before $-s$ contains every fixed interval starting at or after $-s$. Thus we may extend each earlier chain by all remaining fixed intervals. Its original weight is at most the sum $H$ of the preceding fixed entries. This suffices, since all later free entries may be zero.

For $s=n-1,\ldots,2$, set $R=2s-3$ and $H=\lambda_s$. Each of the $H$ parts is at least $R+2$, so \eqref{Alocal} gives $x_0=\cdots=x_{R+1}=0$ before we insert the fixed entry. The free intervals of length $\ell\ge R+2$ have weight $q^{\ell-R-1}$ per copy. Inserting the fixed entry increases $g_t$ by $k_{s-1}$ exactly for $t<R$. Thus at $a=-s$ we multiply by $T_H(q^{-R-1})$ and adjoin $k_{s-1}$ parts equal to $R$. At $a=-1$ with $k_0=0$, one has $h_0=k$, so $x_0=0$ and the matrix is $T_k(1)$. If $k_0>0$, every other interval of positive multiplicity with negative left endpoint contains $[-1,-1]$. Removing the prescribed copies of this point lowers the bound to $k-k_0$ without changing $g$. Adjoining $k_0$ zero parts restores the original bound. This includes $(k,0^n)$.

We next determine the rows at $a=-n$. By \eqref{rectangularrow}
the factor for $(d^{k_n})$ is one since $d$ is even. Set $c=k_{n-1}$
and $H=k_n+c$. Adjoining $c$ parts of size $d-1$ gives the factor
$(-1)^cq^{(d-1)c}$ by Lemma~\ref{lem:insertion}, with rows
\[
 U_{d-1,j}\quad(d-1\le j<d+c-1),\qquad
 e_j^*\quad(d+c\le j<H+d).
\]
Since $D_{d-1}(0)=1$, each $U_{d-1,j}$ is $e_j^*$ plus a linear
combination of $e_r^*$ with $j<r<H+d$. We may therefore replace the
last $k_n$ rows by $U_{d-1,j}$ without changing any determinant in
\eqref{rhovec}. For each of these two ranges, $S_{d-1}-j\ge H+d$,
so the resulting rows are $F_{d-1,j}$.

Before $a=-s$, $1\le s\le n-1$, the rows are $F_{2s-1,j}$ with
the same starting indices \eqref{Aindices} as in type A.
The two ranges above give the case $s=n-1$.
For the induction step we use \eqref{rowshift} and \eqref{adjoin}
as in the proof of Lemma~\ref{Aframe}. We have $0<j<S_{2s-1}/2$,
and the parts after multiplication are at least $2s-2$.
The last multiplication gives $F_{-1,j}$. Since $d$ is even,
the second term in \eqref{Afinalframe} has a plus sign. Adjoining the
$k_0$ zero parts gives the rows of $F_{\mathbf k}^D$ in \eqref{Ablock}.

For $1\le i<n$, the factors for the $k_i$ rows are the same as in
the proof of Lemma~\ref{Aframe}, with the type D value of $d$.
The $k_n$ rows occur in $n-1$ multiplications and contribute
\[
 (-1)^{(n-1)k_n}q^{k_n\sum_{s=1}^{n-1}(n+s-2)}
 =(-1)^{(n-1)k_n}q^{k_n[D-\binom{n-1}2]}.
\]
The $k_0$ zeros give $q^{k_0D}$. This gives $\gamma_{\mathbf k}^D$ in \eqref{Ablock} and proves \eqref{Dframe}.
\end{proof}

We use $c$, $R_a(h)$, $R_s$ and $\mathcal T_a(h)$ as
\hyperref[notation:ADsums]{defined before Lemma~\ref*{lem:Adeterminant}}.
\begin{lemma}\label{lem:Dbilateral}
The generating function for admissible partitions of type D satisfies
\begin{equation}\label{Dbilateral}
 \begin{split}
 D_{\mathbf k}(1,q)&=\frac{q^{E_0+\sum_i(n-i)\lambda_i}}{4(q;q)_\infty^{n-1}(q^2;q^2)_\infty}\det\bigl[\mathcal T_a(a_i)\bigr]_{\substack{0\le a<n\\1\le i\le n}},\\
 E_0&=\frac{n[2n(n-1)-1-(2n-1)k]}{12}.
 \end{split}
\end{equation}
\end{lemma}
\begin{proof}
By \eqref{boundaryseries}, Lemma~\ref{lem:Dframe} and \eqref{momentformula},
\[
 D_{\mathbf k}(1,q)=\gamma_{\mathbf k}^{D}Z(q^{d+2})
 \det\begin{pmatrix}F_{\mathbf k}^{D}\\H^c(q^{d+2})\end{pmatrix}.
\]

The calculation in \eqref{Aphysical}--\eqref{AHmom} applies also to type D.
Since $d$ is even, shifting the summation index by $d$ gives, for $t\ge M$,
\begin{align*}
 R_t&=q^{d(M-t-1/2)}R_{2M-1-t}+v_t,\\
 (v_t)_a&=(-1)^a\bigl(q^{Ma^2/d-(t+1/2)a}-q^{M(d-a)^2/d-(t+1/2)(d-a)}\bigr)\quad(1\le a<d),\quad (v_t)_0=0.
 \end{align*}

The coordinates of $v_t$ at $a=0,d/2$ vanish, and $(v_t)_{d-a}=-(v_t)_a$.
Thus $v_t$ belongs to the column space of $E$ in \eqref{ADblocks}.
For type D, the columns of $\mathscr V$ are
\[
 \mathscr V_t\coloneqq
 \begin{cases}
  \binom{e_t}{0}, & 0\le t<M,\\[3pt]
  \binom{q^{d(M-t-1/2)}e_{2M-1-t}}{[v_t]_E}, & M\le t\le N.
 \end{cases}
\]

Since $R_t=J\mathscr V_t$, \eqref{AHmom} and \eqref{ADdifferences}
give the factorization \eqref{Afactor}. Taking successive differences
in the first $M$ rows of $\mathscr V$ gives
\[
 \bigl(q^r\mathscr A_{s,r}\bigr)_{0\le r<N}=q^{s-1}F_{-1,s-1}
 \qquad(0\le s<M),
\]
by \eqref{Afinalframe}. The first $k_0$ rows are treated by \eqref{AT}.

To evaluate $\det\mathscr A$, adjoin a row of ones to the top of $\mathscr V$ and take successive differences of the columns as in type A. Eliminate the first $M$ identity columns and set $x_\ell=\ell+\tfrac12$. The entries of the remaining block are
\[B_{0\ell}=1-q^{-dx_\ell},\quad B_{a\ell}=(-1)^aq^{-Ma(d-a)/d}(q^{-ax_\ell}-q^{-(d-a)x_\ell}),\quad1\le a\le n-2,\quad0\le\ell\le n-2.\]

Factor $q^{-dx_\ell/2}$ from column $\ell$ and $(-1)^aq^{-Ma(d-a)/d}$ from row $a$. We are left with the symplectic Vandermonde determinant at $q^{x_\ell}$, with the degrees in decreasing order. Its evaluation \cite[Lemma~2, Equation~(2.3)]{Krattenthaler1999} gives
\[
 \det\mathscr A=(-1)^{M+n-1}q^{E_A}P_{\rm sm}^{D},\qquad
 E_A=-\frac{(M+n-1)(n-2)(4n-3)}{12}-\frac{n(n-1)^2}{2},
\]
and
\[P_{\rm sm}^{D}=\prod_{\ell=0}^{n-2}(1-q^{2\ell+1})\prod_{0\le i<j<n-1}(1-q^{j-i})(1-q^{i+j+1}).\]

Thus $\mathscr A$ is invertible over the field of formal Laurent series, since its determinant is a nonzero monomial times a product of factors $1-q^r$ with $r>0$.

For type D, the elements of $U$ in \eqref{boundaryindices} are
$M-a_i-\tfrac12$, $1\le i\le n$, in increasing order. Taking $v=q^{d+2}$
in \eqref{normalizedminor} and expanding along the rows of $F_{\mathbf k}^{D}$ gives
\begin{equation}\label{Dcontract}
 \begin{aligned}
 D_{\mathbf k}(1,q)
 ={}&Z(q^{d+2})c^d\gamma_{\mathbf k}^{D}(-q)^{-k_0}q^{k-\sum T+\binom N2}\\
 &\times\det\mathscr A\,(-1)^{\sum T-\binom k2}\det[R_{M-a_i-1/2},E].
 \end{aligned}
\end{equation}

In the residue rows, take twice the row indexed by $0$, the sums of rows $a$ and $d-a$ for $1\le a\le n-2$, and twice the row indexed by $n-1$, in that order. Then take the differences of rows $a$ and $d-a$ in increasing order of $a$. This row transformation has determinant $(-1)^{\binom{n-1}{2}+1}2^n$ and sends $E$ to $\binom0{2I_{n-2}}$. Consequently,
\[\det[R_{M-a_i-1/2},E]=\frac{(-1)^{\binom{n-1}{2}+1}}4\det\bigl[\mathcal T_a(M-a_i)\bigr]_{\substack{0\le a<n\\1\le i\le n}},\]
where the two fixed residues $0$ and $n-1$ account for the factor $1/4$. Shifting the summation index by $d/2$ and using the symmetry of the residue classes gives
\[\mathcal T_a(M-h)=(-1)^{n-1}q^{(n-1)(h-M/2)}\mathcal T_{n-1-a}(h),\qquad0\le a<n.\]
The residues occur in reverse order. This gives the factor
$(-1)^{\binom n2}q^{(n-1)(\sum_i a_i-nM/2)}.$

The evaluation of $Z(q^{d+2})c^d$ in \eqref{AZscalar} holds for type D
as well, since $(-1)^D=(-1)^{n-1}$ in either type.
Using the two factorizations preceding \eqref{Afinprod} and counting the occurrences of each factor gives
\[\frac{P_{\rm den}}{P_{\rm sm}^{D}}=(q;q)_\infty^{n-1}(q^2;q^2)_\infty\mathcal U_d(q^{d+2})=\prod_{b=d+2}^{2d+2}\prod_{\substack{0<r<b\\r\equiv b\pmod 2}}(1-q^r).\]

For $1\le r\le d$, the multiplicities in $P_{\rm sm}^{D}$ and $P_{\rm den}$ are $n-1-\lfloor r/2\rfloor$ and $d-\lfloor r/2\rfloor+\mathbf1_{r\text{ even}}$, respectively.
 For $d<r\le2d+2$ the multiplicity in $P_{\rm den}$ is $d+1-\lceil r/2\rceil$. Subtracting the multiplicities gives those in the finite product above. Substitution in \eqref{Dcontract} cancels all signs and gives \eqref{Dbilateral}.
The part of the exponent independent of $\lambda$ satisfies
\[kD-\binom k2+\binom N2-D-\frac{M(d+1)(2d+1)}6+E_A-k\binom n2-E_D=E_0.\]

Before cancellation, the exponent determining the sign is
\[(n-1)+\sum_{i=1}^n(i-1)k_i+k_0+(M+n-1)+|\lambda|+\binom{n-1}{2}+1+\binom n2\equiv0\pmod2.\]
The remaining exponent satisfies
\[
 -\sum_{i=1}^n\binom{i-1}{2}k_i+(k-k_0)+(n-2)|\lambda|
 =\sum_{i=1}^n(n-i)\lambda_i,
\]
as required.
\end{proof}

\begin{proof}[Proof of Conjecture~\ref{conj:intro-D}]
For $n=1$, the result follows from the one-row product \eqref{Donecase}
at $z=1$ \cite[Section~4.1]{KRTW2026}. For $n\ge2$, it remains to
evaluate the determinant in Lemma~\ref{lem:Dbilateral}. For $1\le j\le n$, define
\[
 S^D_j(y)\coloneqq \sum_{r\in\mathbb Z}q^{2Mr((n-1)r+j-n)}
 \bigl(y^{dr+j-n}+y^{-dr-j+n}\bigr).
\]

By Macdonald's affine denominator identity~\cite{Macdonald1972} in
the form given by KRTW~\cite[Equation~(A.4)]{KRTW2026} with
$\sigma=\tau=1$, we have
\begin{equation}\label{Dthetaeval}
 \frac{\prod_{i=1}^n y_i^{n-i}}4\det\bigl[S^D_j(y_i)\bigr]_{1\le i,j\le n}
 =(q^{2M};q^{2M})_\infty^n
 \prod_{1\le i<j\le n}\theta(y_i/y_j,y_iy_j;q^{2M}).
\end{equation}

For $a=n-j$, the change of index $\ell=dr-a$ gives $S^D_j(q^h)=(-1)^aq^{-Ma^2/d}\mathcal T_a(h)$. Reversing the order of the residues introduces a sign which cancels the product of the signs $(-1)^a$. Moreover,
\[
 E_0+\sum_i(n-i)\lambda_i=\sum_i(n-i)a_i-\frac Md\sum_{a=0}^{n-1}a^2.
\]
Substituting \eqref{Dthetaeval} into \eqref{Dbilateral} now gives \eqref{eq:intro-D}.

For $k=0$ the same calculation uses
$Z(q^{d+2})\det H^c(q^{d+2})=1$ from Corollary~\ref{extremes}.
\end{proof}

\section{\texorpdfstring{Proofs of Conjectures~\ref*{conj:intro-CD-HL} and~\ref*{conj:intro-nested}}{Proofs of Conjectures 1.7 and 1.8}}\label{sec:CDbivariate}
By the identity of Griffin, Ono and Warnaar \eqref{nestedknown} \cite[Lemma~2.1]{GOW2016}, in the bivariate form given by KRTW \cite[Section~5]{KRTW2026}, Conjecture~\ref{conj:intro-nested} follows from Conjectures~\ref{conj:intro-A-HL} and~\ref{conj:intro-CD-HL}. By Section~\ref{sec:Abivariate}, only types C and D with boundary vector $(k,0^n)$ remain. We first express the type C generating function in terms of intervals.

\begin{lemma}\label{lem:Cinterval}
For $k\ge0$ and $n\ge1$,
\begin{equation}\label{Cinterval}
 C_{k,0^n}(z,q)=E_{k,2n}(zq).
\end{equation}
\end{lemma}
\begin{proof}
By \eqref{arrayparameters}, the fixed entry $k$ occurs at $[-1,-1]$.
For a cell with positive label we have $a+b+1>0$. If $a<0$, then $b\ge-a$,
so $[a,b]$ contains $[-1,-1]$ and hence has multiplicity zero.
Conversely, every interval with $a\ge0$ is incomparable with $[-1,-1]$.
Since all other boundary entries vanish, we need only bound the weight of each chain by $k$. The remaining intervals are precisely those $[a,b]$ with $0\le a\le b\le a+2n$.
Each copy contributes $zq^{a+b+1}=(zq)q^{a+b}$, which proves \eqref{Cinterval}.
\end{proof}

\begin{proof}[Proof of Conjecture~\ref{conj:intro-CD-HL}]
For type D with boundary vector $(k,0^n)$, we use the following identity of KRTW \cite[Proposition~4.4, Equation~(4.6b)]{KRTW2026},
\begin{equation}\label{CDknownboundary}
 D_{k,0^n}(z,q)=C_{k,0^{n-1}}(zq,q),\qquad n\ge1.
\end{equation}

For $n\ge2$, we apply Lemma~\ref{lem:Cinterval} with $n$ replaced by $n-1$ and $z$ by $zq$ to obtain
\begin{equation}\label{Dinterval}
 D_{k,0^n}(z,q)=E_{k,2n-2}(zq^2).
\end{equation}
On applying Theorem~\ref{intervaltheorem} to \eqref{Cinterval} and \eqref{Dinterval}, we obtain \eqref{eq:intro-C-HL} and \eqref{eq:intro-D-HL}.

For the two arrays with a single row, we use the following product formulas of KRTW \cite[Section~4.1 and Proposition~4.8]{KRTW2026},
\begin{align}
 C_k(z,q)
 &=\frac{(z^{k+1}q^{k+1};q^{2k+2})_\infty}{(zq;q^2)_\infty},\label{Czerocase}\\
 D_{k,0}(z,q)
 &=\frac{(z^{k+1}q^{2k+2};q^{2k+2})_\infty}{(zq^2;q^2)_\infty}.\label{Donecase}
\end{align}

The first product counts partitions into odd parts, each with multiplicity at most $k$, and the second counts partitions into even parts with the same bound. Combining these products with the specialization at $t=1$ in \eqref{dzeroproduct}, we obtain the type C identity for $n=0$ and the type D identity for $n=1$. For $k=0$, only the empty partition contributes.

By Theorem~\ref{intervaltheorem}, the substitutions $y=zq$ and $y=zq^2$ give identities in $\mathbb Z[z][[q]]$. This proves Conjecture~\ref{conj:intro-CD-HL}.
\end{proof}

Finally, we apply \eqref{nestedknown} to Conjectures~\ref{conj:intro-A-HL} and~\ref{conj:intro-CD-HL} with $m=2n-1$ in type A, $m=2n$ in type C and $m=2n-2$ in type D. For the second and fourth identities, we replace $z$ by $zq$ in \eqref{nestedknown}, so that the weight is $(zq^2)^{|\lambda|}$. We thus obtain all four identities in Conjecture~\ref{conj:intro-nested} in their stated ranges.

\section{Concluding remarks}\label{sec:conclusion}

We have given a unified proof of eight conjectures of KRTW~\cite{KRTW2026}
on the coloured partitions of CMPP~\cite{CMPP2022} and Primc~\cite{Primc2024}.
The correspondence in \eqref{arrayparameters} preserves the number of parts
and translates the inequalities along paths into bounds on the weights of chains of intervals. For $d\ge1$, Stembridge's identity~\cite[Theorem~1.2]{Stembridge1990}
gives rise to the moment matrix $H^c(v)$. Combining the pairing in Lemma~\ref{dualCauchy} with the transfer identity in Theorem~\ref{transfer} and the initial values in
Lemma~\ref{regularinitial}, we obtain \eqref{stateformula} and \eqref{momentformula}.

Theorem~\ref{intervaltheorem} gives the Hall--Littlewood formulas for
$A_{k,0^n}(z,q)$ and $C_{k,0^n}(z,q)$. The boundary relations of KRTW
\cite[Equation~(3.9a)]{KRTW2026} and \eqref{CDknownboundary} then give the corresponding formulas for
$A_{0^n,k}(z,q)$ and $D_{k,0^n}(z,q)$, respectively. For $d\ge1$,
\eqref{nestedknown} expresses these series as sums over chains of partitions.

In \eqref{momentformula}, the entries with $a<0$ determine which rows to adjoin to $H^c(v)$. Lemma~\ref{lem:insertion} gives the effect of inserting each fixed multiplicity. At $z=1$, the affine denominator identities and
theta determinant evaluations give the products for arbitrary boundary vectors, including Ding's type~C formula~\cite[Theorem~3]{Ding2026} for
$n\ge1$. The character identities in types A and D follow from the
evaluations of KRTW~\cite[Propositions~A.1 and~A.2]{KRTW2026}.

In a subsequent paper we shall prove the three remaining conjectures of KRTW
\cite[Conjectures~2.2,~4.9 and~5.2]{KRTW2026}.

\section*{Statements and Declarations}

\noindent\textbf{Acknowledgments.}
The author thanks Matthew Russell and S.~Ole Warnaar for their
valuable comments. Special thanks are due to Tanay Wakhare for his
helpful suggestions, which simplified the proof of Lemma~\ref{lem:insertion}. This work was supported by the Qinlan project of Jiangsu Province.

\medskip
\noindent{\bf Competing Interests.}
The author declares no competing interests.

\noindent\textbf{Data Availability Statement.}
Data sharing is not applicable, since no datasets were generated or analysed in this study.

\end{document}